\documentclass[11pt,reqno]{amsart}
\usepackage[margin=1in]{geometry}
\usepackage[T1]{fontenc}
\usepackage{amssymb,mathtools}
\usepackage{microtype}
\usepackage[nocompress]{cite}
\usepackage[shortlabels]{enumitem}
\usepackage{aliascnt}
\usepackage[colorlinks,citecolor=red,linkcolor=blue,urlcolor=blue]{hyperref}

\newtheorem{thm}{Theorem}[section]
\newaliascnt{lem}{thm}
\newtheorem{lem}[lem]{Lemma}
\aliascntresetthe{lem}
\newaliascnt{prop}{thm}
\newtheorem{prop}[prop]{Proposition}
\aliascntresetthe{prop}
\theoremstyle{definition}
\newtheorem{defn}[thm]{Definition}
\theoremstyle{remark}
\newaliascnt{rem}{thm}
\newtheorem{rem}[rem]{Remark}
\aliascntresetthe{rem}

\numberwithin{equation}{section}
\setlist[enumerate]{font=\normalfont}
\allowdisplaybreaks[1]

\newcommand{\R}{\mathbb R}
\newcommand{\N}{\mathbb N}
\newcommand{\E}{\mathbb E}
\newcommand{\bP}{\mathbb P}
\newcommand{\PP}{\mathbb P_{\!\sigma}}
\newcommand{\rH}{\mathrm H}
\newcommand{\rL}{\mathrm L}
\newcommand{\rC}{\mathrm C}
\newcommand{\rW}{\mathrm W}
\newcommand{\cB}{\mathcal B}
\newcommand{\cF}{\mathcal F}
\newcommand{\cR}{\mathcal R}
\newcommand{\cS}{\mathcal S}
\newcommand{\bfe}{\boldsymbol e}
\newcommand{\eps}{\varepsilon}
\newcommand{\del}{\partial}
\newcommand{\rd}{\,\mathrm d}
\newcommand{\Hax}[1]{\rH^{#1}_{\sigma,\mathrm{ax}}(\R^3)}
\newcommand{\ip}[2]{\langle #1,#2\rangle}
\DeclareMathOperator{\mdiv}{div}
\DeclareMathOperator{\Id}{Id}
\DeclarePairedDelimiter{\norm}{\lVert}{\rVert}

\title[Swirl noise for axisymmetric Navier--Stokes]{Regularization of Axisymmetric\\ Navier--Stokes Flows by Swirl Noise}

\author{Felix Brandt}
\address{Department of Mathematics, University of Southern California, Los Angeles, CA 90089, USA}
\email{fbrandt@usc.edu}
\author{Igor Kukavica}
\address{Department of Mathematics, University of Southern California, Los Angeles, CA 90089, USA}
\email{kukavica@usc.edu}


\begin{document}

\begin{abstract}
Global regularity for the three-dimensional axisymmetric Navier--Stokes equations is classical without swirl and remains open with swirl.
We study these equations with multiplicative It\^o noise driven by a single Brownian motion and acting only on the swirl.
For arbitrary axisymmetric divergence-free initial data in~$\rH^2(\R^3)$, we prove that linear noise yields global solutions with positive probability for every noise strength, with an explicit bound showing that this probability tends to one as the noise strength increases.
We further show that, almost surely, all sufficiently large noise strengths yield global solutions, which converge away from the initial time to the flow without swirl starting from the meridional part of the initial velocity.
For amplitudes depending on the solution, we obtain almost sure global existence if the amplitude is any positive multiple of the maximal inward radial speed, or if it depends on the swirl alone and grows at the scaling-critical rate, in both cases up to a logarithmic factor.
The proofs use a stochastic exponential transformation and pathwise estimates showing that the resulting damping of the swirl controls vortex stretching.
\end{abstract}

\maketitle

\section{Introduction}

Regularization by noise, the phenomenon that a suitable random perturbation improves the well-posedness of an evolution equation, has attracted considerable attention in recent years.
For the three-dimensional Euler and Navier--Stokes equations and related models several noise mechanisms are known to prevent blow-up with high probability.
These include large linear multiplicative noise as studied by Glatt-Holtz and Vicol~\cite{GHV:14} as well as R\"ockner et al.~\cite{RZZ:14}, superlinear multiplicative noise as investigated by Bagnara et al.~\cite{BMX:25} and Hong et al.~\cite{HLL:24}, and transport noise, see, for example, the work of Flandoli and Luo~\cite{FL:21} or Agresti~\cite{Agr:26}.
In the case of superlinear noise, blow-up is even excluded almost surely~\cite{BMX:25,HLL:24}.
In all of these results, the noise acts on the whole velocity field.
In~\cite{BK:26}, we showed that on the torus a noise acting through a single velocity component suffices, where for linear noise the part of the initial data not reached by the noise has to vanish.

In this paper, we consider \emph{axisymmetric} flows on~$\R^3$.
In cylindrical coordinates $(r,\theta,z)$, the velocity of such a flow is of the form $v=v^r\bfe_r+v^\theta\bfe_\theta+v^z\bfe_z$ with components which do not depend on $\theta$, and the angular component $v^\theta$ is called the swirl.
Without swirl, the global regularity of axisymmetric solutions to the Navier--Stokes equations is classical, see the work of Ladyzhenskaya~\cite{Lad:68} as well as Ukhovskii and Yudovich~\cite{UY:68}.
With swirl, it is a well-known open problem.
Since the swirl is the component which obstructs regularity, it is natural to ask whether a noise that acts on the swirl alone already regularizes the flow.
We investigate this question for the equation
\[
    \rd v=\bigl(\nu\Delta v-(v\cdot\nabla)v-\nabla p\bigr)\rd t+\gamma\,v^\theta\bfe_\theta\rd W_t,\quad\mdiv v=0,
\]
where $W$ is a real Brownian motion, the stochastic term is understood in the sense of It\^o, and the amplitude $\gamma$ does not depend on the space variable.

In our first main result, \autoref{thm:linear}, the noise strength $\gamma>0$ is constant, so that the noise is linear.
We show that for arbitrary axisymmetric initial data $v_0 \in \rH^2(\R^3)$ the solution is global with positive probability for every $\gamma>0$, and that this probability tends to one at an explicit rate as~$\gamma\to\infty$.
In contrast to the linear noise of~\cite{BK:26} and to the result of Du and Zhang~\cite{DZ:19} for small initial swirl and noise, no condition on the initial data is needed.
In \autoref{thm:path}, we fix one Brownian path and regard the solutions as functions of~$\gamma$.
Then, almost surely, all $\gamma$ above a random threshold lead to global solutions, uniformly for initial data in bounded subsets of~$\rH^2(\R^3)$.
Moreover, as $\gamma\to\infty$, the solutions converge in~$\rH^2$, uniformly on compact subintervals of $(0,\infty)$, to the axisymmetric flow without swirl with initial value $v_0^r\bfe_r+v_0^z\bfe_z$.

Regularity of the axisymmetric Navier--Stokes equations with swirl is known under additional conditions, for instance on the circulation $rv^\theta$, as shown by Zhang~\cite{QSZ:15}, Lei and Zhang~\cite{LZ:17}, Wei~\cite{Wei:16}, and Palasek~\cite{Pal:26}, or on the radial velocity, see the articles of Neustupa and Pokorn\'y~\cite{NP:00,NP:01}.
In particular, it is noted in~\cite[Remark~2]{NP:01} that only the negative part $v^r_-=\max\{-v^r,0\}$ of the radial velocity, which describes the flow towards the axis, enters the estimate of the swirl.
A weighted interior criterion in terms of this negative part was formulated in~\cite{Kub:10}, see also~\cite{ZZ:16}.
For smooth finite-energy data with bounded initial circulation, Zhang~\cite{QSZ:26} showed that blow-up at time $T$ can be ruled out under the one-sided bound $\norm{v^r_-(t)}_{\rL^\infty}\le C(T-t)^{-1/2}$.

These criteria suggest letting the amplitude $\gamma$ of the noise depend on the inflow $v^r_-$.
In our third main result, \autoref{thm:weak}, we show that such amplitudes lead to global solutions almost surely, again for arbitrary initial data.
More precisely, this is the case if $\gamma$ is proportional to $\norm{v^r_-}_{\rL^\infty}$, with an arbitrary positive constant.
\autoref{thm:weak} also applies to amplitudes which depend on the swirl alone and grow like~$\norm{v^\theta/r}_{\rL^4}^{4/5}$, up to a logarithmic factor.

Let us briefly describe the main ideas underlying the proofs.
Since the noise multiplies the swirl by the same factor at every point in space, we can transform the system, as in~\cite{GHV:14,RZZ:14}, by dividing~$v^\theta$ by the stochastic exponential
\[
    \mathcal E_t=\exp\Bigl(\int_0^t\gamma\rd W_s-\frac12\int_0^t\gamma^2\rd s\Bigr).
\]
The rescaled swirl $\bar v^\theta=v^\theta/\mathcal E$ then solves the swirl equation without the stochastic term, and the meridional part $v^r\bfe_r+v^z\bfe_z$ only sees the swirl through the centrifugal force, which carries the factor~$\mathcal E^2$, see~\eqref{eq:transformed}.
In other words, the problem becomes deterministic for each path, and the noise only enters through $\mathcal E$.
The It\^o correction of $\mathcal E$ damps the swirl as outlined below.

For the transformed system we follow the energy method of Lei and Zhang~\cite[Section~4]{LZ:17}, who estimate $V=v^\theta/\sqrt r$ together with $\Omega=\omega^\theta/r$, where $\omega^\theta=\del_zv^r-\del_rv^z$ is the angular component of the vorticity.
These quantities form a loop: $\Omega$ controls $v^r/r$, which stretches the swirl, and the swirl feeds back into $\Omega$ through the centrifugal force.
In \autoref{lem:pair}, the stretching lets $\norm{\bar V^2}_{\rL^2}^2$ with~$\bar V=V/\mathcal E$ grow at most at the rate $c_*\norm\Omega_{\rL^2}^{4/3}$, with a constant $c_*>0$, while the source term in the energy of $\Omega$ carries the factor~$\mathcal E^4$.
\autoref{lem:envelope} then bounds $\norm{V^2}_{\rL^2}$ and $\norm\Omega_{\rL^2}$ in terms of the single process
\[
    Q_t=\mathcal E_t^4e^{I_t},\quad\text{where}\quad I_t=c_*\int_0^t\norm\Omega_{\rL^2}^{4/3}\rd s .
\]
In the exponent of $Q$, the damping rate $2\gamma^2$ produced by the It\^o correction competes with the growth rate $c_*\norm\Omega_{\rL^2}^{4/3}$ caused by the vortex stretching, whereas the stochastic integral in $\mathcal E$ causes random fluctuations, which we control by the maximal inequality of \autoref{lem:maximal}.
By the continuation criterion of \autoref{lem:continuation}, bounds for $\norm{V^2}_{\rL^2}$ and $\norm\Omega_{\rL^2}$ suffice for global existence, so the meridional part itself does not need to be damped.

In the setting of \autoref{thm:linear}, where $\gamma$ is constant, the damping wins against the vortex stretching as long as $\norm\Omega_{\rL^2}$ stays below a level which grows with~$\gamma$.
The random fluctuations of the noise do not become larger as $\gamma$ increases, so $\norm\Omega_{\rL^2}$ stays below this level with a probability which tends to one as $\gamma\to\infty$.
For small $\gamma$ we change the probability measure such that the Brownian motion is pushed in a direction which keeps the swirl small, and this shows that every $\gamma>0$ leads to global solutions with positive probability.
For \autoref{thm:path} we apply the same argument to all large $\gamma$ at once.

For a constant amplitude the damping rate is fixed, while the vortex stretching may become arbitrarily strong, so this argument cannot give global existence almost surely.
In \autoref{thm:weak}, the damping grows with the solution, and we combine it with the approach of the deterministic regularity criteria~\cite{CFZ:17,LZ:17,Wei:16}, whose estimates are closed by assuming that the circulation $rv^\theta$ is small near the axis.
Here, the damping produces this smallness, see \autoref{rem:circulation}.

This paper is organized as follows.
In \autoref{sec:main}, we fix the axisymmetric setting, introduce the model under consideration, and state the three main theorems of the paper.
\autoref{sec:local} contains the local theory, a maximal inequality for the stochastic exponential $\mathcal E$, and the transformation to a system which is deterministic for each path.
In \autoref{sec:pathwise}, we derive pathwise estimates in terms of the single process $Q$, and we provide a continuation criterion for the maximal solution.
\autoref{sec:proof-lin}, \autoref{sec:proof-path}, and \autoref{sec:proof-weak} are dedicated to the proofs of the main results, \autoref{thm:linear}, \autoref{thm:path}, and \autoref{thm:weak}, respectively.
\autoref{app:calculus} collects useful formulas in cylindrical coordinates and elementary properties of axisymmetric fields.

\section{The model and main results}\label{sec:main}

In this section, we fix the axisymmetric setting, introduce the model under investigation, define a local and maximal solution, and state the three main theorems of this paper.

In the following, we write $x=(x_h,x_3)$ with $x_h=(x_1,x_2)$, and use cylindrical coordinates~$r=|x_h|$,~$\theta$, and $z=x_3$, with $\bfe_r=(x_h/r,0)$, $\bfe_\theta=(x_h^\perp/r,0)$, $x_h^\perp=(-x_2,x_1)$, and $\bfe_z=\bfe_3$.
A vector field $v$ on~$\R^3$ is axisymmetric if we may write $v=v^r(r,z)\bfe_r+v^\theta(r,z)\bfe_\theta+v^z(r,z)\bfe_z$. 
All spatial norms and integrals are taken over $\R^3$ unless indicated otherwise, and $\norm\cdot_{\rL^p}$ denotes the~$\rL^p(\R^3)$-norm. 
For $s\ge0$ we denote by $\Hax s$ the closed subspace of axisymmetric divergence-free fields in $\rH^s(\R^3;\R^3)$.
Moreover, $\PP$ is the Leray projection, and we denote the convective term by~$\cB(f_1,f_2)=\PP\bigl((f_1\cdot\nabla)f_2\bigr)$, with $\cB(f_1)=\cB(f_1,f_1)$. 
For an axisymmetric vector field $v$ we write
\[
    b=v^r\bfe_r+v^z\bfe_z \eqqcolon \cR v \quad \text{and} \quad  w=v^\theta\bfe_\theta \eqqcolon \cS v
\]
for the meridional and swirl parts, respectively.

Let $\omega^\theta=\del_zv^r-\del_r v^z$.
Then, the vorticity of the meridional part $b$ is given by $\nabla\times b=\omega^\theta\bfe_\theta$.
The properties of the projections $\cR$ and $\cS$ and the estimates for $\omega^\theta$ and $\Omega=\omega^\theta/r$ that we use throughout the paper are collected in Lemmas~\ref{lem:axi} and~\ref{lem:elliptic}.

Next, we introduce the stochastic setting and the model under consideration.
Let $W$ be a real Brownian motion on a filtered probability space with filtration $(\cF_t)_{t\ge0}$ satisfying the usual conditions, with probability $\bP$ and expectation $\E$. 
For $\nu>0$ we consider
\begin{equation}\label{eq:model}
    \rd v=\bigl(\nu\Delta v-\cB(v)\bigr)\rd t+\gamma\,v^\theta\bfe_\theta\rd W_t,\quad v(0)=v_0,
\end{equation}
where the amplitude $\gamma$ is either a positive constant, in the case of linear noise addressed in \autoref{thm:linear} and \autoref{thm:path}, or depends on the solution through $\gamma=g(\norm{v^r_-}_{\rL^\infty})$ or $\gamma=g(\norm{v^\theta/r}_{\rL^4})$ as in \autoref{thm:weak}, with a locally Lipschitz function $g\colon[0,\infty)\to\R$ and the inflow $v^r_-=\max\{-v^r,0\}$. 
Note that in all cases, the noise is purely azimuthal and divergence-free. 

We now make precise the notions of a local, a maximal, and a global solution to~\eqref{eq:model}.

\begin{defn}
Let $v_0\in\Hax2$. 
A \emph{local solution} of~\eqref{eq:model} is a pair $(v,\tau)$, where $\tau$ is a stopping time with $\tau>0$ a.s.\ and $v$ is a progressively measurable process on $[0,\tau)$ with values in $\Hax2$, such that there are stopping times $\tau_n\uparrow\tau$ with $v\in\rC([0,\tau_n];\Hax2)\cap\rL^2(0,\tau_n;\Hax3)$ a.s.\ and
\[
    v(t)=v_0+\int_0^t\bigl(\nu\Delta v-\cB(v)\bigr)\rd s+\int_0^t\gamma\,v^\theta\bfe_\theta\rd W_s\quad\text{for }t\le\tau_n ,
\]
in $\rL^2(\R^3)$. 
A local solution $(v,\tau_*)$ is \emph{maximal} if every local solution $(v',\tau')$ satisfies $\tau'\le\tau_*$ and~$v'=v$ on $[0,\tau')$ a.s. 
It is \emph{global} if $\tau_*=\infty$ a.s.
\end{defn}

The following result on local well-posedness and a blow-up criterion is proved in \autoref{sec:local}.

\begin{prop}\label{prop:local}
For every $v_0\in\Hax2$ and each of the above amplitudes,~\eqref{eq:model} has a unique maximal solution $(v,\tau_*)$, and
\begin{equation}\label{eq:blowup}
    \bP\Bigl(\tau_*<\infty,\ \sup_{t<\tau_*}\norm{v(t)}_{\rH^2}<\infty\Bigr)=0 .
\end{equation}
\end{prop}

Our first main result concerns linear swirl noise, i.e., a constant amplitude $\gamma>0$.
The result states that the solution is global with probability tending to one as $\gamma\to\infty$, at an explicit rate and with exponential decay of the swirl in part~(a), and that it is global with positive probability for every $\gamma>0$ in part~(b).
The proof of this theorem is given in \autoref{sec:proof-lin}.

\begin{thm}\label{thm:linear}
Let $v_0\in\Hax2$, and assume that $\gamma>0$ is a constant.
\begin{enumerate}[(a)]
    \item Let $\delta\in(0,2)$. 
    There exist $C$ and $\gamma_0$, depending on $\nu$, $\norm{v_0}_{\rH^2}$, and $\delta$, such that for all $\gamma\ge\gamma_0$ there is an event of probability at least $1-C\gamma^{-3(2-\delta)/8}$ on which the maximal solution $(v,\tau_*)$ of~\eqref{eq:model} is global and
    \begin{equation}\label{eq:decay}
        \Bigl\|\frac{(v^\theta(t))^2}r\Bigr\|_{\rL^2}^2\le\Bigl\|\frac{(v_0^\theta)^2}r\Bigr\|_{\rL^2}^2\exp\bigl(4\gamma W_t-(2-\delta)\gamma^2t\bigr)\quad\text{for all } t\ge0.
    \end{equation}
    Since $W_t/t\to0$ holds a.s., the norm $\norm{(v^\theta)^2/r}_{\rL^2}$ decays exponentially on this event.
    \item There are a universal constant $p_*>0$ and a constant $C$, depending on $\nu$ and $\norm{v_0}_{\rH^2}$, such that the maximal solution $(v,\tau_*)$ of~\eqref{eq:model} satisfies $\bP(\tau_*=\infty)\ge p_*e^{-C/\gamma^2}$ for every $\gamma>0$.
\end{enumerate}
\end{thm}

Next, we fix one Brownian path and regard the solutions as functions of the constant amplitude~$\gamma$.
For this purpose we construct the solutions for all $\gamma>0$ path by path in \autoref{sec:proof-path}, where we also prove the theorem below, and for each fixed $\gamma$ they coincide a.s.\ with the maximal solution from \autoref{prop:local}.
The theorem states that, almost surely, all sufficiently large $\gamma$ yield global solutions, uniformly for initial data in bounded subsets of $\Hax2$, see~(a), and that the solutions converge to the flow without swirl as $\gamma\to\infty$, see~(b).

\begin{thm}\label{thm:path}
Let $\gamma>0$ be constant.
\begin{enumerate}[(a)]
    \item Let $\Theta<\infty$ and $\delta\in(0,2)$.
    There exists $B_*<\infty$ a.s.\ such that for all $\gamma\ge B_*$ and all~$v_0\in\Hax2$ with $\norm{v_0}_{\rH^2}\le\Theta$, the maximal solution $(v,\tau_*)$ of~\eqref{eq:model} is global and satisfies the decay estimate~\eqref{eq:decay}.
    \item Let $v_0\in\Hax2$, let $(v,\tau_*)$ be the maximal solution of~\eqref{eq:model}, and let $b^0$ be the axisymmetric Navier--Stokes flow without swirl with the initial value $\cR v_0$.
    Then, a.s., the solution is global for all sufficiently large $\gamma$, and for all $0<t_*\le T<\infty$ we have
    \[
        \sup_{t_*\le t\le T}\norm{v(t)-b^0(t)}_{\rH^2}\to0\quad\text{as }\gamma\to\infty .
    \]
\end{enumerate}
\end{thm}

Our third main result below, whose proof is in \autoref{sec:proof-weak}, concerns amplitudes $\gamma$ which depend on the solution.
It shows that such amplitudes yield global solutions almost surely.
More precisely, it suffices that the amplitude grows sufficiently fast as a function of either the maximal inflow $\norm{v^r_-}_{\rL^\infty}$ as in~(a) or the swirl quantity $\norm{v^\theta/r}_{\rL^4}$ as in~(b).

\begin{thm}\label{thm:weak}
Suppose that $v_0\in\Hax2$.
\begin{enumerate}[(a)]
    \item Let $\gamma=g(\norm{v^r_-}_{\rL^\infty})$ where $g$ satisfies
    \begin{equation}\label{eq:domination-inf}
        \liminf_{s\to\infty}\frac{g(s)^2\log(e+s)}{s^2}>\frac1{2\nu} .
    \end{equation}
    Then, the maximal solution $(v,\tau_*)$ of~\eqref{eq:model} is global a.s.
    \item Let $\gamma=g(\norm{v^\theta/r}_{\rL^4})$ where $g$ satisfies
    \begin{equation}\label{eq:domination-swirl}
        \liminf_{s\to\infty}\frac{g(s)^2\log(e+s)}{s^{8/5}}>0 .
    \end{equation}
    Then, the maximal solution $(v,\tau_*)$ of~\eqref{eq:model} is global a.s.
\end{enumerate}
\end{thm}

We conclude this section with a few remarks on the above main results.
The first one concerns an open question for linear noise.

\begin{rem}
\autoref{thm:path}(a) shows that the set of noise strengths for which the solution blows up is bounded a.s.
It remains an open problem whether linear swirl noise gives global solutions almost surely for a fixed constant $\gamma$.
\end{rem}

Next, we give examples of admissible amplitudes in \autoref{thm:weak}.

\begin{rem}
(1) \autoref{thm:weak}(a) applies to $\gamma=K\norm{v^r_-}_{\rL^\infty}$ for every $K>0$, and even to amplitudes which are smaller by a logarithm, such as $g(s)=Ks/\sqrt{\log(e+s)}$ with $K>(2\nu)^{-1/2}$.
For~$\gamma=K\norm{v^r_-}_{\rL^\infty}$, the noise is switched off for flows without inflow, and the accumulated damping~$\int_0^t\gamma^2\rd s$ is, up to the factor $K^2$, the quantity of the one-sided regularity criterion in~\cite{NP:01,Kub:10}.

(2) \autoref{thm:weak}(b) applies, e.g., to $g(s)=Ks(1+s)^{-1/5}$ and to $g(s)=Ks(1+s)^{-1/5}\log(e+s)^{-1/2}$ with every $K>0$.

Both $K\norm{v^r_-}_{\rL^\infty}$ and $K\norm{v^\theta/r}_{\rL^4}^{4/5}$ are critical in the sense that they are multiplied by $\lambda$ under the scaling $v_\lambda(t,x)=\lambda v(\lambda^2t,\lambda x)$, so that the damping rate $\gamma^2$ scales like the vortex stretching.
\end{rem}

Finally, we relate \autoref{thm:weak} to the deterministic regularity criteria in terms of the circulation.

\begin{rem}\label{rem:circulation}
Zhang~\cite{QSZ:15} proved regularity under a bound $|rv^\theta|\le C|\log r|^{-\sigma}$ on the circulation near the axis with $\sigma>2$, and related criteria allowing weaker logarithmic decay were obtained in~\cite{LZ:17,Wei:16,Pal:26}.
For the amplitudes of \autoref{thm:weak}(a), \autoref{lem:weight} shows that such a bound with some~$\sigma>2$ holds a.s.\ on bounded time intervals, without any assumption on the initial circulation.
In this sense, the noise produces the hypothesis of the deterministic criteria, and the proof of \autoref{thm:weak}(a) then follows their energy method for two vorticity quantities.
For the amplitudes of \autoref{thm:weak}(b), the estimate for the truncated circulation in \autoref{lem:radius} plays the same role.
\end{rem}

\section{Local theory and the transformed system}\label{sec:local}

In this section, we first prove \autoref{prop:local}, i.e., the existence of a unique maximal solution~$(v,\tau_*)$ of~\eqref{eq:model} together with the blow-up criterion~\eqref{eq:blowup}.
We then introduce the stochastic exponential $\mathcal E$, establish a maximal inequality for it in \autoref{lem:maximal}, and divide the swirl by $\mathcal E$ in \autoref{lem:transform}, which turns~\eqref{eq:model} into a system that is deterministic for each path.
Finally, \autoref{lem:smooth} shows that the solution of this system is smooth in space for positive times, which justifies the computations in the following sections.
 
\begin{proof}[Proof of \autoref{prop:local}]
We use the critical variational setting of Agresti and Veraar~\cite{AV:24} in the form of~\cite[Theorem~3.1]{BK:26}, i.e., in the $\rL^2$-setting of~\cite[Theorems~4.7, 5.1, 5.2, and~6.2]{AV:25} without time weights, for the Gelfand triple $\bigl(\Hax3,\Hax2,\Hax1\bigr)$ with the pairing $\ip\varphi f=((\Id-\Delta)\varphi,f)_{\rH^1}$, the linear operator $\nu(\Id-\Delta)$, the drift $\nu v-\cB(v)$, and the noise coefficient $\gamma\,v^\theta\bfe_\theta$.

The operator $\Id-\Delta$ and its inverse commute with the rotations about the $x_3$-axis and with the divergence.
Therefore, the operator $\Id-\Delta$ maps $\Hax3$ isomorphically onto $\Hax1$, so that the three spaces indeed form a Gelfand triple with respect to the pairing above, and~$\ip\varphi{\nu(\Id-\Delta)\varphi}=\nu\norm\varphi_{\rH^3}^2$, i.e., the linear operator is coercive.

Moreover, since $\Hax1$ and $\Hax3$ are closed subspaces of $\rH^1$ and $\rH^3$, for $\vartheta\in(0,1)$, the real interpolation spaces satisfy $\bigl(\Hax1,\Hax3\bigr)_{\vartheta,1}\hookrightarrow\bigl(\rH^1,\rH^3\bigr)_{\vartheta,1}\hookrightarrow\rH^{1+2\vartheta}$, so that Sobolev estimates in $\rH^{1+2\vartheta}$ can be used to verify the growth conditions. 
Due to $\norm{\cB(f_1,f_2)}_{\rH^1}\le C\norm{f_1}_{\rH^2}\norm{f_2}_{\rH^2}$, the convection satisfies the subcritical growth condition~(H2) of~\cite[Theorem~3.1]{BK:26} with interpolation parameter $\vartheta=\frac58$. 

By \autoref{lem:axi} and $\rH^1\hookrightarrow\rL^4$, the linear map $v\mapsto v^\theta/r$ is bounded from $\Hax2$ to $\rL^4$.
Besides, the embedding $\rH^2\hookrightarrow\rL^\infty$ yields that $v\mapsto \norm{v^r_-}_{\rL^\infty}$ is Lipschitz on $\Hax2$.
Since $g$ is locally Lipschitz and $\cS$ is bounded on $\Hax2$ by \autoref{lem:axi}, the noise coefficient is locally Lipschitz from $\Hax2$ to itself, which is also subcritical.

In summary,~\cite[Theorem~3.1]{BK:26} gives the unique maximal solution $(v,\tau_*)$ of~\eqref{eq:model}, along with the blow-up criterion~\eqref{eq:blowup}.
\end{proof}

For the maximal solution $(v,\tau_*)$ resulting from \autoref{prop:local} we fix a sequence of stopping times~$\tau_n\uparrow\tau_*$ such that $\tau_n<\tau_*$ and $\sup_{t\le\tau_n}\norm{v(t)}_{\rH^2}\le n$.

Before transforming the equations, we introduce the stochastic exponential underlying the transformation.
For $t<\tau_*$ we define
\[
    M_t=\int_0^t\gamma\rd W_s,\quad A_t=\int_0^t\gamma^2\rd s,\quad\mathcal E_t=\exp\Bigl(M_t-\frac12A_t\Bigr),\quad \bar v^\theta=\frac{v^\theta}{\mathcal E}, \quad \text{and} \quad \bar w=\bar v^\theta\bfe_\theta=\frac{w}{\mathcal E}.
\]
Since $\gamma$ is bounded on $[0,\tau_n]$, $M$ is a continuous local martingale on $[0,\tau_*)$, and $A$ is absolutely continuous.
Therefore, $\mathcal E$ is continuous and strictly positive on $[0,\tau_*)$ a.s.

In the next lemma, we establish a maximal inequality for the process $e^{4M_t-\lambda A_t}$, which controls the factor $\mathcal E^4=e^{4M-2A}$ in the estimates of \autoref{sec:pathwise}.
We remark that the lemma does not require information on $A$ near $\tau_*$.

\begin{lem}\label{lem:maximal}
For all $\lambda>0$ and $R\ge1$ we have
\begin{equation}\label{eq:maximal}
    \bP\Bigl(\sup_{t<\tau_*}e^{4M_t-\lambda A_t}\ge R\Bigr)\le R^{-\lambda/8} .
\end{equation}
In particular, $\sup_{t<\tau_*}\mathcal E_t<\infty$ a.s.
\end{lem}
\begin{proof}
For each $n$ the process
\[
    X^n_t=\exp\Bigl(\frac\lambda2M_{t\wedge\tau_n}-\frac{\lambda^2}8A_{t\wedge\tau_n}\Bigr)=\Bigl(e^{4M_{t\wedge\tau_n}-\lambda A_{t\wedge\tau_n}}\Bigr)^{\lambda/8}
\]
is the stochastic exponential of the continuous local martingale $\frac\lambda2M_{\cdot\wedge\tau_n}$, whose quadratic variation is~$\frac{\lambda^2}4A_{\cdot\wedge\tau_n}$. 
This implies that $X^n$ is a positive local martingale with $X^n_0=1$, and therefore a supermartingale. The maximal inequality for nonnegative supermartingales gives $\bP(\sup_{t\le T}X^n_t\ge c)\le c^{-1}$ for $c>0$, and with $c=R^{\lambda/8}$, we obtain
\[
    \bP\Bigl(\sup_{t\le T\wedge\tau_n}e^{4M_t-\lambda A_t}\ge R\Bigr)\le R^{-\lambda/8}
\]
for all $n$ and $T$.
Passing to the limits $n,T\to\infty$ gives~\eqref{eq:maximal} with $>R$ in place of $\ge R$, and applying this with $R-\eps$ and letting $\eps\downarrow0$ gives~\eqref{eq:maximal}.
The last assertion is the case $\lambda=2$, since~$\mathcal E^4=e^{4M-2A}$.
\end{proof}

In the following lemma, we divide the swirl by the stochastic exponential $\mathcal E$.
The meridional part $b$ and the rescaled swirl $\bar w$ then solve a system without stochastic integrals, in which the swirl equation no longer contains $\gamma$ and the noise only enters the meridional equation through the factor $\mathcal E^2$.

\begin{lem}\label{lem:transform}
A.s., for every $n$, the pair $(b,\bar w)$ belongs to $\rW^{1,2}(0,\tau_n;\rH^1)\cap\rL^2(0,\tau_n;\rH^3)$ and solves
\begin{equation}\label{eq:transformed}
    \del_tb=\nu\Delta b-\cB(b)-\mathcal E^2\cB(\bar w)\quad \text{and} \quad \del_t\bar w=\nu\Delta\bar w-(b\cdot\nabla)\bar w-\frac{v^r}r\bar w .
\end{equation}
\end{lem}
\begin{proof}
We apply $\cR$ and $\cS$ to~\eqref{eq:model} and use \autoref{lem:axi}(iii), $\cR\cS=0$ as well as $\cB(w)=\mathcal E^2\cB(\bar w)$ to obtain the first equation and $\rd w=\bigl(\nu\Delta w-(b\cdot\nabla)w-(v^r/r)w\bigr)\rd t+\gamma w\rd W_t$.
From the identity~$\rd\mathcal E^{-1}=\mathcal E^{-1}(-\gamma\rd W_t+\gamma^2\rd t)$, together with It\^o's product rule, we get
\begin{equation*}
    \begin{aligned}
        \rd\bar w
        &=\mathcal E^{-1}\Bigl(\nu\Delta w-(b\cdot\nabla)w-\frac{v^r}rw\Bigr)\rd t+\mathcal E^{-1}\bigl(\gamma w-\gamma w\bigr)\rd W_t+\mathcal E^{-1}\bigl(\gamma^2w-\gamma^2w\bigr)\rd t\\
        &= \Bigl(\nu\Delta\bar w-(b\cdot\nabla)\bar w-\frac{v^r}r\bar w\Bigr)\rd t,
    \end{aligned}
\end{equation*}
where the last term in the first line consists of the drift of $\mathcal E^{-1}$ and the covariation.
Hence, the stochastic terms and the It\^o corrections cancel, and since $\mathcal E$ does not depend on $x$, we obtain the second equation.
\end{proof}

The system~\eqref{eq:transformed} is deterministic for each path: 
It contains no stochastic differential, and the randomness enters only through the positive continuous coefficient $\mathcal E^2$.
In scalar form, the second equation and the equation for $\Omega=\omega^\theta/r$ read
\begin{align}
    \del_t\bar v^\theta+b\cdot\nabla\bar v^\theta+\frac{v^r}r\bar v^\theta&=\nu\Bigl(\Delta-\frac1{r^2}\Bigr)\bar v^\theta,\label{eq:ubar}\\
    \del_t\Omega+b\cdot\nabla\Omega&=\nu\Bigl(\Delta+\frac2r\del_r\Bigr)\Omega+\mathcal E^2\del_z\Bigl(\frac{(\bar v^\theta)^2}{r^2}\Bigr).\label{eq:Omega}
\end{align}
Up to the factor $\mathcal E^2$, these are the equation for the swirl in~\cite[(1-1)]{LZ:17} and the equation for $\Omega$ in~\cite[(1-8)]{LZ:17}, applied to the pair $(b,\bar w)$.
The equation for $\Omega$ follows by taking the curl of the first equation in~\eqref{eq:transformed} and dividing by $r$, where~\eqref{eq:A-L} is used for the viscous term and the stretching term~$\frac{v^r}r\omega^\theta$ in~\eqref{eq:omega} below cancels with $\omega^\theta\,b\cdot\nabla\frac1r=-\frac{v^r}r\Omega$.

We shall also use the equation for $\omega^\theta=r\,\Omega$, see~\cite[(2-3)]{LZ:17}, which is given by
\begin{equation}\label{eq:omega}
    \del_t\omega^\theta+(b\cdot\nabla)\omega^\theta=\nu\Bigl(\Delta-\frac1{r^2}\Bigr)\omega^\theta+\frac{v^r}r\omega^\theta+\frac{\mathcal E^2}r\del_z(\bar v^\theta)^2 .
\end{equation}
These equations require more regularity than \autoref{lem:transform} provides.
The next lemma shows that the solution is smooth in space for positive times.
It allows us to carry out all computations below on~$(0,\tau_*)$.

\begin{lem}\label{lem:smooth}
A.s., we have $(b,\bar w)\in\rC((0,\tau_*);\rH^j)$ for every $j\in\N$.
\end{lem}
\begin{proof}
Let $[t_0,t_1]\subset(0,\tau_*)$, and write the transformed system~\eqref{eq:transformed} as $\del_tU=\nu\Delta U-N(U)$ with~$U=(b,\bar w)$. 
We have $[t_0,t_1]\subset[0,\tau_n]$ for some $n$, so $v\in\rC([t_0,t_1];\rH^2)\cap\rL^2(t_0,t_1;\rH^3)$. 
Since~$\cR$ and $\cS$ are bounded on $\rH^2$ and on $\rH^3$ by \autoref{lem:axi}, and $\mathcal E$ is continuous and strictly positive on~$[t_0,t_1]$, the same holds for $U=(b,\mathcal E^{-1}w)$.
In particular, $\norm U_{\rL^\infty}\le C\norm U_{\rH^2}$ is bounded on $[t_0,t_1]$. 

We now show by induction on $j\ge2$ that 
\begin{equation}\label{eq:ind-on-reg}
    U\in\rC((t_0,t_1];\rH^j)\cap\rL^2_{\rm loc}((t_0,t_1];\rH^{j+1}).
\end{equation}
The base case $j=2$ holds by the above argument.
Assume that~\eqref{eq:ind-on-reg} holds for some $j$, and let $t'\in(t_0,t_1)$ be such that $U(t')\in\rH^{j+1}$, which is the case for a.e.\ $t'$. 
By~\eqref{eq:A-convection}, we have~$(v^r/r)\bar w=(\bar w\cdot\nabla)b$, and $(f_1\cdot\nabla)f_2=\mdiv(f_2\otimes f_1)$ for divergence-free $f_1$. 
We infer that
\[
    N(U)=\bigl(\PP\mdiv(b\otimes b)+\mathcal E^2\,\PP\mdiv(\bar w\otimes\bar w),\ \mdiv(\bar w\otimes b+b\otimes\bar w)\bigr).
\]
Thanks to the boundedness of $\PP$ on $\rH^j$, the product estimate
\[
    \norm{fg}_{\rH^{j+1}}\le C_j\bigl(\norm f_{\rL^\infty}\norm g_{\rH^{j+1}}+\norm g_{\rL^\infty}\norm f_{\rH^{j+1}}\bigr)
\]
gives $\norm{N(U)}_{\rH^j}\le C_j(1+\mathcal E^2)\norm U_{\rL^\infty}\norm U_{\rH^{j+1}}$, so that $N(U)\in\rL^2(t',t_1;\rH^j)$.
Thus, $U$ solves the inhomogeneous heat equation $\del_tU-\nu\Delta U=-N(U)$ on $[t',t_1]$ with a forcing in $\rL^2(t',t_1;\rH^j)$ and an initial value in $\rH^{j+1}$. 
Standard $\rL^2$-theory of the heat equation, applied to $(\Id-\Delta)^{j/2}U$, then implies that $U\in\rC([t',t_1];\rH^{j+1})\cap\rL^2(t',t_1;\rH^{j+2})$. 
Since $t'$ can be chosen arbitrarily close to $t_0$, this shows~\eqref{eq:ind-on-reg} with $j+1$ in place of $j$, completing the induction.
\end{proof}

\section{Pathwise estimates}\label{sec:pathwise}

In this section, we derive pathwise estimates for the transformed system~\eqref{eq:transformed}.
In \autoref{lem:pair}, we establish coupled inequalities for the swirl and the vorticity, which reflect that each of the two quantities drives the growth of the other.
\autoref{lem:envelope} combines these inequalities into bounds in terms of a single process, which captures the competition between the damping caused by the noise and the vortex stretching.
Finally, \autoref{lem:continuation} shows that bounds for the swirl and the vorticity already suffice for global existence.
Throughout this section, $v_0\in\Hax2$, and $(v,\tau_*)$ is the maximal solution of~\eqref{eq:model} for any of the amplitudes above.
All estimates hold for a.e.\ path.

Following Lei and Zhang~\cite[Section~4]{LZ:17}, who estimate $V=v^\theta/\sqrt r$ together with $\Omega$, we use $V$ and its rescaled version $\bar V=V/\mathcal E=\bar v^\theta/\sqrt r$, so that
\[
    \norm{V^2}_{\rL^2}^2=\Bigl\|\frac{(v^\theta)^2}r\Bigr\|_{\rL^2}^2=\mathcal E^4\norm{\bar V^2}_{\rL^2}^2 .
\]
Since $\mathcal E_0=1$, both $V$ and $\bar V$ have the initial value $V_0=v_0^\theta/\sqrt r$, and $\norm{V_0^2}_{\rL^2}^2=\norm{(v_0^\theta)^2/r}_{\rL^2}^2$ is finite since $\norm{v_0^\theta}_{\rL^\infty}\le C\norm{v_0}_{\rH^2}$ by Sobolev's embedding and $\norm{v_0^\theta/r}_{\rL^2}\le\norm{\nabla w_0}_{\rL^2}$ by \autoref{lem:axi}(i). Similarly, $\Omega_0=\omega_0^\theta/r$ denotes the initial value of $\Omega$.

We start with the coupled inequalities for the swirl and the vorticity in the lemma below.
The estimate for $\bar V$ is a quartic estimate of the kind in~\cite{Kub:10,ZZ:16}.
We emphasize that the noise only enters through the factor $\mathcal E^4$ in the estimate for $\Omega$.

\begin{lem}\label{lem:pair}
There is a constant $c_*>0$, depending only on $\nu$, such that, a.s., $\norm{\bar V^2}_{\rL^2}^2$ and $\norm\Omega_{\rL^2}^2$ are continuous on $[0,\tau_*)$, continuously differentiable on $(0,\tau_*)$, and for all $t\in(0,\tau_*)$, it holds that
\begin{align}
    \frac{\rd}{\rd t}\norm{\bar V^2}_{\rL^2}^2+\nu\norm{\nabla\bar V^2}_{\rL^2}^2+2\nu\Bigl\|\frac{\bar v^\theta}r\Bigr\|_{\rL^4}^4&\le c_*\norm\Omega_{\rL^2}^{4/3}\norm{\bar V^2}_{\rL^2}^2,\label{eq:H}\\
    \frac{\rd}{\rd t}\norm\Omega_{\rL^2}^2+\nu\norm{\nabla\Omega}_{\rL^2}^2&\le\nu^{-1}\mathcal E^4\Bigl\|\frac{\bar v^\theta}r\Bigr\|_{\rL^4}^4 .\label{eq:Z}
\end{align}
\end{lem}
\begin{proof}
Let $t>0$.
By \autoref{lem:smooth} and the Sobolev embedding, $b$ and $\bar w$ are smooth in $x$ with bounded derivatives. 
The swirl fields $\bar w$ and $\omega^\theta\bfe_\theta$ vanish on the $x_3$-axis, so that $|\bar v^\theta|\le\norm{\nabla\bar w}_{\rL^\infty} r$ and $|\omega^\theta|\le Cr$.
In particular, $\bar v^\theta/r$ and $\Omega$ are bounded, and $\nabla\Omega\in\rL^2$ follows from~\eqref{eq:sensor}. 
Thus, the boundary terms at the axis in the integrations by parts below vanish, except for one term in the energy of $\Omega$, which has a sign. 
The terms at infinity also vanish:
All fluxes are integrable due to $b,\bar w\in\rH^j$ for every $j$ and $\bar v^\theta/r\in\rL^2\cap\rL^\infty$.
Consequently, we may integrate by parts against a smooth cutoff at scale $R$ and let $R\to\infty$.

We start with the derivation of~\eqref{eq:H}.
To this end, from~\eqref{eq:ubar}, we deduce that $\bar V=\bar v^\theta/\sqrt r$ satisfies
\begin{equation}\label{eq:bar-V}
    \del_t\bar V+b\cdot\nabla\bar V+\frac32\,\frac{v^r}r\bar V=\nu\Bigl(\Delta+\frac1r\del_r-\frac3{4r^2}\Bigr)\bar V\quad\text{for }r>0,
\end{equation}
see also~\cite[(4-1)]{LZ:17}. 
Testing~\eqref{eq:bar-V} with $4\bar V^3$, we find that the first term gives the time derivative of~$\norm{\bar V^2}_{\rL^2}^2$, the transport term vanishes due to $\mdiv b=0$, and the third term gives $6\int(v^r/r)\bar V^4\rd x$.
By the elementary identity $|\nabla\bar V^2|^2=4\bar V^2|\nabla\bar V|^2$, an integration by parts yields
\[
    4\int\bar V^3\Delta\bar V\rd x=-12\int\bar V^2|\nabla\bar V|^2\rd x=-3\norm{\nabla\bar V^2}_{\rL^2}^2 .
\]
From the first identity in~\eqref{eq:A-ibp} and the observation that $\bar V^4=(\bar v^\theta)^4/r^2$ vanishes on the axis, it follows that $4\int r^{-1}\bar V^3\del_r\bar V\rd x=\int r^{-1}\del_r\bar V^4\rd x=0$, and the last term gives $-3\norm{\bar v^\theta/r}_{\rL^4}^4$, since~$\bar V^4/r^2=(\bar v^\theta/r)^4$. 
In summary, we obtain
\begin{equation}\label{eq:quartic}
    \frac{\rd}{\rd t}\norm{\bar V^2}_{\rL^2}^2+3\nu\norm{\nabla\bar V^2}_{\rL^2}^2+3\nu\Bigl\|\frac{\bar v^\theta}r\Bigr\|_{\rL^4}^4=-6\int\frac{v^r}r\bar V^4\rd x .
\end{equation}
By \autoref{lem:elliptic}, the interpolation $\norm{\bar V^2}_{\rL^{12/5}}\le\norm{\bar V^2}_{\rL^2}^{3/4}\norm{\bar V^2}_{\rL^6}^{1/4}$, the Sobolev inequality, and Young's inequality, we estimate the right-hand side of~\eqref{eq:quartic} by
\[
    -6\int\frac{v^r}r\bar V^4\rd x\le6\Bigl\|\frac{v^r}r\Bigr\|_{\rL^6}\norm{\bar V^2}_{\rL^{12/5}}^2\le C\norm\Omega_{\rL^2}\norm{\bar V^2}_{\rL^2}^{3/2}\norm{\nabla\bar V^2}_{\rL^2}^{1/2}\le2\nu\norm{\nabla\bar V^2}_{\rL^2}^2+c_*\norm\Omega_{\rL^2}^{4/3}\norm{\bar V^2}_{\rL^2}^2 .
\]
Inserting this bound into~\eqref{eq:quartic} and keeping only $2\nu\norm{\bar v^\theta/r}_{\rL^4}^4$ of the last term on the left-hand side establishes~\eqref{eq:H}.

Next, we address~\eqref{eq:Z}, for which we test~\eqref{eq:Omega} with $2\Omega$. 
The transport term vanishes, and by the first identity in~\eqref{eq:A-ibp} with $\Phi=\Omega^2$, we get
\[
    2\nu\int\frac2r\,\Omega\,\del_r\Omega\rd x=-4\pi\nu\int_\R\Omega(0,z)^2\rd z\le0 .
\]
In view of $(\bar v^\theta)^2/r^2=\bar V^2/r$, the source term equals $-2\mathcal E^2\int r^{-1}\del_z\Omega\,\bar V^2\rd x$, so that
\[
    \frac{\rd}{\rd t}\norm\Omega_{\rL^2}^2+2\nu\norm{\nabla\Omega}_{\rL^2}^2\le2\mathcal E^2\Bigl\|\frac{\bar v^\theta}r\Bigr\|_{\rL^4}^2\norm{\del_z\Omega}_{\rL^2}\le\nu\norm{\nabla\Omega}_{\rL^2}^2+\nu^{-1}\mathcal E^4\Bigl\|\frac{\bar v^\theta}r\Bigr\|_{\rL^4}^4 ,
\]
which is precisely~\eqref{eq:Z}.

Finally, we discuss the continuity and integration from $t = 0$.
By \autoref{lem:smooth} and~\eqref{eq:transformed}, $\norm{\bar V^2}_{\rL^2}^2$ and $\norm\Omega_{\rL^2}^2$ are continuously differentiable on $(0,\tau_*)$. 
They are also continuous at $t=0$: By~\eqref{eq:sensor}, the linear map $v\mapsto\Omega$ is bounded from $\rH^2$ to $\rL^2$, and by $\rH^2\hookrightarrow\rL^\infty$ and \autoref{lem:axi}(i), the quadratic map $\bar w\mapsto\bar V^2=(\bar v^\theta)^2/r$ is locally Lipschitz from $\rH^2$ to $\rL^2$.
Moreover, $v$ and $\bar w=\mathcal E^{-1}w$ belong to~$\rC([0,\tau_*);\rH^2)$.
Consequently,~\eqref{eq:H} and~\eqref{eq:Z} may be integrated over $[t_0,t]$ for $0<t_0<t<\tau_*$, and then $t_0\downarrow0$.
\end{proof}

The following lemma is the key step for the linear noise.
It combines the two inequalities of \autoref{lem:pair}, which are coupled through the term $\frac{v^r}r$ in~\eqref{eq:quartic}, controlled by $\Omega$, and the source term~$\mathcal E^2\del_z((\bar v^\theta)^2/r^2)$ in~\eqref{eq:Omega}, into bounds for $\norm{V^2}_{\rL^2}^2$ and $\norm\Omega_{\rL^2}^2$ in terms of the single process
\begin{equation}\label{eq:Q}
    Q_t=\exp\bigl(4M_t-2A_t+I_t\bigr)=\mathcal E_t^4e^{I_t},\quad\text{where}\quad I_t=c_*\int_0^t\norm\Omega_{\rL^2}^{4/3}\rd s .
\end{equation}
In the exponent of $Q$, the damping $-2A_t$ produced by the noise competes with the growth $I_t$, which stems from the right-hand side of~\eqref{eq:quartic}.
The global existence proofs in Sections~\ref{sec:proof-lin} and~\ref{sec:proof-path} reduce to controlling~$Q$.

\begin{lem}\label{lem:envelope}
A.s., for all $t<\tau_*$, we have
\begin{equation}\label{eq:envelope}
    \norm{V(t)^2}_{\rL^2}^2\le\norm{V_0^2}_{\rL^2}^2\,Q_t\quad \text{and} \quad \norm{\Omega(t)}_{\rL^2}^2+\nu\int_0^t\norm{\nabla\Omega}_{\rL^2}^2\rd s\le\norm{\Omega_0}_{\rL^2}^2+\frac{\norm{V_0^2}_{\rL^2}^2}{2\nu^2}\sup_{s\le t}Q_s .
\end{equation}
\end{lem}
\begin{proof}
From the bound~\eqref{eq:H}, it follows that $\frac{\rd}{\rd t}(e^{-I}\norm{\bar V^2}_{\rL^2}^2)\le-2\nu e^{-I}\norm{\bar v^\theta/r}_{\rL^4}^4$.
Thus, an integration in time yields
\[
    e^{-I_t}\norm{\bar V(t)^2}_{\rL^2}^2+2\nu\int_0^te^{-I}\Bigl\|\frac{\bar v^\theta}r\Bigr\|_{\rL^4}^4\rd s\le\norm{V_0^2}_{\rL^2}^2 .
\]
The first bound asserted in~\eqref{eq:envelope} follows from the identities $\norm{V^2}_{\rL^2}^2=\mathcal E^4\norm{\bar V^2}_{\rL^2}^2$ and $Q=\mathcal E^4e^I$. 
Moreover, integrating~\eqref{eq:Z}, invoking $\mathcal E^4=Q\,e^{-I}$, and using the previous estimate, we obtain
\[
    \norm{\Omega(t)}_{\rL^2}^2+\nu\int_0^t\norm{\nabla\Omega}_{\rL^2}^2\rd s\le\norm{\Omega_0}_{\rL^2}^2+\frac1\nu\sup_{s\le t}Q_s\int_0^te^{-I}\Bigl\|\frac{\bar v^\theta}r\Bigr\|_{\rL^4}^4\rd s\le\norm{\Omega_0}_{\rL^2}^2+\frac{\norm{V_0^2}_{\rL^2}^2}{2\nu^2}\sup_{s\le t}Q_s,
\]
which shows the second bound in~\eqref{eq:envelope}.
\end{proof}

We conclude this section with a continuation criterion, on which the global existence proofs in the following sections rely.
It shows that the solution can only blow up if $\norm{V^2}_{\rL^2}$ or $\norm\Omega_{\rL^2}$ becomes unbounded.

\begin{lem}\label{lem:continuation}
For every $T<\infty$ it holds that
\[
    \bP\Bigl(\tau_*\le T,\ \sup_{t<\tau_*}\bigl(\norm{V(t)^2}_{\rL^2}^2+\norm{\Omega(t)}_{\rL^2}^2\bigr)<\infty\Bigr)=0 .
\]
\end{lem}
\begin{proof}
By~\eqref{eq:blowup}, it suffices to show that $\norm{v(t)}_{\rH^2}$ is bounded on $[0,\tau_*)$ for a.e.\ path with $\tau_*\le T$ on which $\norm{V^2}_{\rL^2}$ and $\norm\Omega_{\rL^2}$ are bounded. 
We fix such a path, on which also $\sup_{t<\tau_*}\mathcal E_t<\infty$ by \autoref{lem:maximal}.
The constants below may depend on this path.
As in the proof of \autoref{lem:pair}, the differential inequalities below are derived for $t>0$ and extend to $t=0$ by continuity.

We first show a bound for the meridional part $b$ in $\rH^1$.
To this end, we test the first equation in~\eqref{eq:transformed} with $b$, and then use the cancellation $(\cB(b),b)_{\rL^2}=0$ and the identity $(w\cdot\nabla)w=-r^{-1}(v^\theta)^2\bfe_r$ to infer that
\begin{equation}\label{eq:v-energy}
    \frac12\frac{\rd}{\rd t}\norm b_{\rL^2}^2+\nu \norm{\nabla b}_{\rL^2}^2=\int v^r\frac{(v^\theta)^2}r\rd x\le\norm b_{\rL^2}\norm{V^2}_{\rL^2}.
\end{equation}
Thus, $\norm{b(t)}_{\rL^2}\le\norm{b_0}_{\rL^2}+\int_0^t\norm{V^2}_{\rL^2}\rd s$ is bounded. 
We also test the vorticity equation~\eqref{eq:omega}, in which~$\mathcal E^2(\bar v^\theta)^2=(v^\theta)^2$, with $2\omega^\theta$. 
Since $\norm{\omega^\theta}_{\rL^2}=\norm{\nabla b}_{\rL^2}$ by~\eqref{eq:vort-norms}, the time derivative is that of~$\norm{\nabla b}_{\rL^2}^2$.
The transport term vanishes due to $\mdiv b=0$.
By the gradient formula for a swirl field~\eqref{eq:A-gradient} and~\eqref{eq:vort-norms}, the viscous term equals $-2\nu(\norm{\nabla\omega^\theta}_{\rL^2}^2+\norm{\omega^\theta/r}_{\rL^2}^2)=-2\nu\norm{\Delta b}_{\rL^2}^2$.
An integration by parts in $z$ in the source term then yields
\begin{equation}\label{eq:est-nabla-b}
    \frac{\rd}{\rd t}\norm{\nabla b}_{\rL^2}^2+2\nu\norm{\Delta b}_{\rL^2}^2=2\int\frac{v^r}r(\omega^\theta)^2\rd x-2\int\del_z\omega^\theta\,\frac{(v^\theta)^2}r\rd x .
\end{equation}
For the first term on the right-hand side of~\eqref{eq:est-nabla-b} we write $(v^r/r)(\omega^\theta)^2=v^r\omega^\theta\Omega$ and use the estimates $\norm{v^r}_{\rL^6}\le C\norm{\nabla b}_{\rL^2}$ as well as $\norm{\omega^\theta}_{\rL^3}\le\norm{\omega^\theta}_{\rL^2}^{1/2}\norm{\omega^\theta}_{\rL^6}^{1/2}\le C\norm{\nabla b}_{\rL^2}^{1/2}\norm{\Delta b}_{\rL^2}^{1/2}$, where~$\norm{\omega^\theta}_{\rL^6}\le C\norm{\nabla(\omega^\theta\bfe_\theta)}_{\rL^2}$ by the Sobolev inequality.
Combining these estimates with H\"older's and Young's inequalities, we obtain
\[
    2\int\frac{v^r}r(\omega^\theta)^2\rd x\le2\norm{v^r}_{\rL^6}\norm{\omega^\theta}_{\rL^3}\norm\Omega_{\rL^2}\le C\norm{\nabla b}_{\rL^2}^{3/2}\norm{\Delta b}_{\rL^2}^{1/2}\norm\Omega_{\rL^2}\le\frac\nu2\norm{\Delta b}_{\rL^2}^2+C_\nu\norm\Omega_{\rL^2}^{4/3}\norm{\nabla b}_{\rL^2}^2 .
\]
For the second term on the right-hand side of~\eqref{eq:est-nabla-b}, since $\bfe_\theta$ does not depend on $z$, we have the estimate $|\del_z\omega^\theta|=|\del_z(\omega^\theta\bfe_\theta)|\le|\nabla(\omega^\theta\bfe_\theta)|$.
By~\eqref{eq:vort-norms}, this yields $\norm{\del_z\omega^\theta}_{\rL^2}\le\norm{\nabla(\omega^\theta\bfe_\theta)}_{\rL^2}=\norm{\Delta b}_{\rL^2}$. 
By the Cauchy--Schwarz inequality, the second term on the right-hand side of~\eqref{eq:est-nabla-b} is therefore at most $2\norm{\Delta b}_{\rL^2}\norm{V^2}_{\rL^2}$, which is bounded by $\frac\nu2\norm{\Delta b}_{\rL^2}^2+2\nu^{-1}\norm{V^2}_{\rL^2}^2$. 
Combining the estimates of both terms on the right-hand side of~\eqref{eq:est-nabla-b}, we get
\[
 \frac{\rd}{\rd t}\norm{\nabla b}_{\rL^2}^2+\nu\norm{\Delta b}_{\rL^2}^2\le C_\nu\norm\Omega_{\rL^2}^{4/3}\norm{\nabla b}_{\rL^2}^2+2\nu^{-1}\norm{V^2}_{\rL^2}^2 .
\]
Since $\norm\Omega_{\rL^2}$ and $\norm{V^2}_{\rL^2}$ are bounded and $\tau_*\le T$, Gronwall's inequality yields the boundedness of~$\norm{\nabla b}_{\rL^2}$ as well as
\begin{equation}\label{eq:L2H2-est-of-b}
    \int_0^{\tau_*}\norm{\Delta b}_{\rL^2}^2\rd t<\infty.
\end{equation}

Next, we show that the rescaled swirl $\bar w$ is bounded in $\rH^1$.
For this purpose we test the second equation in~\eqref{eq:transformed} with $2\bar w$ and with $-2\Delta\bar w$.
Observing that \autoref{lem:axi}(i) implies $|v^r\bar w|/r\le|b||\nabla\bar w|$, and using the interpolation estimate $\norm{\nabla\bar w}_{\rL^3}\le C\norm{\nabla\bar w}_{\rL^2}^{1/2}\norm{\Delta\bar w}_{\rL^2}^{1/2}$, we then get
\begin{align*}
    \frac{\rd}{\rd t}\norm{\bar w}_{\rL^2}^2+2\nu\norm{\nabla\bar w}_{\rL^2}^2&\le2\norm b_{\rL^6}\norm{\nabla\bar w}_{\rL^2}\norm{\bar w}_{\rL^3}\le C\norm{\nabla b}_{\rL^2}\norm{\nabla\bar w}_{\rL^2}^{3/2}\norm{\bar w}_{\rL^2}^{1/2}\\
    &\le\nu\norm{\nabla\bar w}_{\rL^2}^2+C_\nu\norm{\nabla b}_{\rL^2}^4\norm{\bar w}_{\rL^2}^2
\end{align*}
and
\begin{align*}
    \frac{\rd}{\rd t}\norm{\nabla\bar w}_{\rL^2}^2+2\nu\norm{\Delta\bar w}_{\rL^2}^2&\le4\norm b_{\rL^6}\norm{\nabla\bar w}_{\rL^3}\norm{\Delta\bar w}_{\rL^2}\le C\norm{\nabla b}_{\rL^2}\norm{\nabla\bar w}_{\rL^2}^{1/2}\norm{\Delta\bar w}_{\rL^2}^{3/2}\\
    &\le\nu\norm{\Delta\bar w}_{\rL^2}^2+C_\nu\norm{\nabla b}_{\rL^2}^4\norm{\nabla\bar w}_{\rL^2}^2.
\end{align*}
At this stage, we invoke that $\norm{\nabla b}_{\rL^2}$ is bounded on $[0,\tau_*)$, as shown above, and that $\bar w(0)=w_0$ due to $\mathcal E_0=1$. 
An application of Gronwall's inequality thus shows the boundedness of $\norm{\bar w}_{\rL^2}$ and~$\norm{\nabla\bar w}_{\rL^2}$ as well as 
\begin{equation}\label{eq:L2H2-est-of-w}
    \int_0^{\tau_*}\norm{\Delta\bar w}_{\rL^2}^2\rd t<\infty.
\end{equation}
In particular, we find that $\bar w$ is bounded in $\rH^1$.

It remains to deduce the boundedness of $v$ in~$\rH^2$.
We have proved that $U=(b,\bar w)$ is bounded in $\rH^1$ on $[0,\tau_*)$, and~\eqref{eq:L2H2-est-of-b} and~\eqref{eq:L2H2-est-of-w} give $\int_0^{\tau_*}\norm{\Delta U}_{\rL^2}^2\rd t<\infty$.
Thanks to $\tau_*\le T$ and~$\norm U_{\rH^2}^2\le C(\norm U_{\rH^1}^2+\norm{\Delta U}_{\rL^2}^2)$, it follows that~$\int_0^{\tau_*}\norm U_{\rH^2}^2\rd t<\infty$.
We now upgrade this to a bound which is uniform in time. 
We write~\eqref{eq:transformed} as~$\del_tU=\nu\Delta U-N(U)$, where, by~\eqref{eq:A-convection}, we have $N(U)=\bigl(\cB(b)+\mathcal E^2\cB(\bar w),\ (b\cdot\nabla)\bar w+(\bar w\cdot\nabla)b\bigr)$.
From~$(f,g)_{\rH^2}=((\Id-\Delta)^{1/2}f,(\Id-\Delta)^{3/2}g)_{\rL^2}$, we deduce the estimate $|(f,g)_{\rH^2}|\le\norm f_{\rH^1}\norm g_{\rH^3}$, where~$\norm g_{\rH^3}^2=\norm g_{\rH^2}^2+\norm{\nabla g}_{\rH^2}^2$. 
Together with~$\norm{\cB(f_1,f_2)}_{\rH^1}\le C\norm{f_1}_{\rH^2}\norm{f_2}_{\rH^2}$, this gives
\[
    \norm{N(U)}_{\rH^1}\le C\bigl(1+\mathcal E^2\bigr)\norm U_{\rH^2}^2\quad \text{and} \quad |(N(U),U)_{\rH^2}|\le\norm{N(U)}_{\rH^1}\bigl(\norm U_{\rH^2}+\norm{\nabla U}_{\rH^2}\bigr).
\]
By \autoref{lem:transform}, we have $U\in\rL^2(0,\tau_n;\rH^3)$ and $\del_tU\in\rL^2(0,\tau_n;\rH^1)$, so that $\norm U_{\rH^2}^2$ is absolutely continuous on $[0,\tau_n]$ for every $n$.
Taking the $\rH^2$-inner product of $\del_tU=\nu\Delta U-N(U)$ with $U$, and using $(\Delta U,U)_{\rH^2}=-\norm{\nabla U}_{\rH^2}^2$, we obtain, with $S=1+\norm U_{\rH^2}^2$, the estimate
\[
    \frac12\frac{\rd}{\rd t}\norm U_{\rH^2}^2+\nu\norm{\nabla U}_{\rH^2}^2\le C\bigl(1+\mathcal E^2\bigr)\norm U_{\rH^2}^2\bigl(\norm U_{\rH^2}+\norm{\nabla U}_{\rH^2}\bigr)\le\frac\nu2\norm{\nabla U}_{\rH^2}^2+C_\nu\bigl(1+\mathcal E^4\bigr)S^2.
\]
In summary, we find that
\[
    S'\le C_\nu\bigl(1+\sup\mathcal E^4\bigr)S\cdot S .
\]
Since $\int_0^{\tau_*}S\rd t<\infty$ as shown above, the coefficient $C_\nu(1+\sup\mathcal E^4)S$ is integrable, and Gronwall's inequality shows that $S$ is bounded, which in turn implies that~$v=b+\mathcal E\bar w$ is bounded in $\rH^2$, as desired.
\end{proof}

\section{Proof of \autoref{thm:linear}}\label{sec:proof-lin}

This section is dedicated to the proof of the first main result, \autoref{thm:linear}.
Throughout, $\gamma>0$ is constant, so that $M_t=\gamma W_t$, $A_t=\gamma^2t$, and $Q_t=\exp(4\gamma W_t-2\gamma^2t+I_t)$ by~\eqref{eq:Q}.
For part~(a) we use that the damping in the exponent of $Q$ dominates the vortex stretching as long as $\norm\Omega_{\rL^2}^2$ stays below a level of order $\gamma^3$, and \autoref{lem:envelope} together with the maximal inequality of \autoref{lem:maximal} shows that this level is reached only with small probability.
Part~(b) follows by a change of measure.

\begin{proof}[Proof of \autoref{thm:linear}(a)]
If $v_0^\theta=0$, then \autoref{lem:envelope} gives $V\equiv0$ and $\norm{\Omega(t)}_{\rL^2}^2\le\norm{\Omega_0}_{\rL^2}^2$ on~$[0,\tau_*)$, and the solution is global by \autoref{lem:continuation}. 
We may thus assume $v_0^\theta\neq0$, and we introduce~$L_\gamma=(\delta\gamma^2/c_*)^{3/2}$ and $\xi=\inf\{t<\tau_*:\norm{\Omega(t)}_{\rL^2}^2\ge L_\gamma\}$, with $\inf\emptyset=\infty$.
Let now $\gamma$ be so large that~$L_\gamma\ge2\norm{\Omega_0}_{\rL^2}^2$ and $\nu^2L_\gamma\ge\norm{V_0^2}_{\rL^2}^2$. 
As long as $\norm\Omega_{\rL^2}^2\le L_\gamma$, we have $c_*\norm\Omega_{\rL^2}^{4/3}\le\delta\gamma^2$.
By definition of $I_t$, it follows that $I_t\le\delta\gamma^2t$, and~\eqref{eq:Q} yields
\begin{equation}\label{eq:Q-linear}
    Q_t\le e^{4\gamma W_t-(2-\delta)\gamma^2t} .
\end{equation}
On $\{\xi=\infty\}$, this holds on $[0,\tau_*)$, and the right-hand side is bounded a.s.\ by \autoref{lem:maximal}. 
From \autoref{lem:envelope}, we infer that $\norm{V^2}_{\rL^2}^2\le\norm{V_0^2}_{\rL^2}^2\,Q$ and $\norm\Omega_{\rL^2}^2$ are bounded as well.
Thus, \autoref{lem:continuation} implies that the solution is global a.s.\ on $\{\xi=\infty\}$, and $\norm{V^2}_{\rL^2}^2\le\norm{V_0^2}_{\rL^2}^2\,Q$ together with~\eqref{eq:Q-linear} gives~\eqref{eq:decay}.

On the other hand, on $\{\xi<\infty\}$, we have $\xi<\tau_*$ and $\norm{\Omega(\xi)}_{\rL^2}^2=L_\gamma$ by continuity, and~\eqref{eq:Q-linear} holds on $[0,\xi]$.
The estimate~\eqref{eq:envelope} then leads to
\[
    \tfrac12L_\gamma\le L_\gamma-\norm{\Omega_0}_{\rL^2}^2\le\frac{\norm{V_0^2}_{\rL^2}^2}{2\nu^2}\sup_{s\le\xi}e^{4\gamma W_s-(2-\delta)\gamma^2s}.
\]
Finally, we apply \autoref{lem:maximal} with $\lambda=2-\delta$ and $R=\nu^2L_\gamma/\norm{V_0^2}_{\rL^2}^2\ge1$ to get
\[
    \bP(\xi<\infty)\le\Bigl(\frac{\norm{V_0^2}_{\rL^2}^2}{\nu^2L_\gamma}\Bigr)^{(2-\delta)/8}=C\gamma^{-3(2-\delta)/8} .\qedhere
\]
\end{proof}

For the proof of \autoref{thm:linear}(b) we use the function $\psi(t)=(1+t)^{1/3}-1$, which has three properties.
First, $\min\{t,t^{1/3}\}\le4\psi(t)$, so that $\psi$ grows fast enough to dominate $I_t$ in \autoref{lem:bootstrap}.
Second, $e^{-\psi/2}$ is integrable on $(0,\infty)$, which controls the swirl in the same lemma.
Third, $\int_0^\infty\psi'(t)^2\rd t=\frac13$, so that a drift proportional to $\psi'$ has finite cost in Girsanov's theorem.

\begin{lem}\label{lem:bootstrap}
Let $L_0=\norm{\Omega_0}_{\rL^2}^2+\nu^{-2}\norm{V_0^2}_{\rL^2}^2+1$. There is a constant $K_*$, depending only on $\nu$ and~$\norm{v_0}_{\rH^2}$, such that for a.e.\ path, if $t_1<\tau_*$ and $Q_t\le2e^{-\psi(t)}$ for all $t\le t_1$, then $\norm{\Omega(t)}_{\rL^2}^2\le L_0-1$ as well as $I_t\le K_*\psi(t)$ for all $t\le t_1$.
\end{lem}
\begin{proof}
From~\eqref{eq:envelope} and the assumed bound $Q_t\le2e^{-\psi(t)}$, it follows that $\norm{V^2}_{\rL^2}^2\le2\norm{V_0^2}_{\rL^2}^2e^{-\psi}$ and~$\norm\Omega_{\rL^2}^2+\nu\int_0^t\norm{\nabla\Omega}_{\rL^2}^2\rd s\le L_0-1$ on $[0,t_1]$.
Thus, $\int_0^{t_1}\norm{V^2}_{\rL^2}\rd t\le\sqrt2\norm{V_0^2}_{\rL^2}\int_0^\infty e^{-\psi/2}\rd t=:C_1$, which does not depend on $t_1$, and the energy estimate~\eqref{eq:v-energy} of $b$ yields $\frac{\rd}{\rd t}\norm b_{\rL^2}^2\le2\norm b_{\rL^2}\norm{V^2}_{\rL^2}$, so $\norm{b(t)}_{\rL^2}\le\norm{b_0}_{\rL^2}+\int_0^t\norm{V^2}_{\rL^2}\rd s\le\norm{b_0}_{\rL^2}+C_1$ for $t\le t_1$. 
Inserting this bound into~\eqref{eq:v-energy} and integrating gives
\[
    \nu\int_0^{t_1}\norm{\nabla b}_{\rL^2}^2\rd t\le\frac12\norm{b_0}_{\rL^2}^2+\bigl(\norm{b_0}_{\rL^2}+C_1\bigr)C_1 .
\]
The above estimate $\nu\int_0^{t_1}\norm{\nabla\Omega}_{\rL^2}^2\rd t\le L_0-1$,~\eqref{eq:ZrD}, and the Cauchy--Schwarz inequality give
\[
    \int_0^t\norm\Omega_{\rL^2}^2\rd s\le\Bigl(\int_0^t\norm{\nabla b}_{\rL^2}^2\rd s\Bigr)^{1/2}\Bigl(\int_0^t\norm{\nabla\Omega}_{\rL^2}^2\rd s\Bigr)^{1/2}\le C\quad\text{for }t\le t_1 .
\]
Finally, combining this estimate with $\norm\Omega_{\rL^2}^2\le L_0-1$ and H\"older's inequality, we conclude that~$I_t=c_*\int_0^t\norm\Omega_{\rL^2}^{4/3}\rd s\le C\min\{t,t^{1/3}\}\le K_*\psi(t)$ for all $t \le t_1$.
\end{proof}

With \autoref{lem:bootstrap} at hand, we prove \autoref{thm:linear}(b) by a change of measure, under which the Brownian motion acquires a negative drift proportional to $\psi'$.
By \autoref{lem:bootstrap}, this drift dominates the vortex stretching as long as $Q\le2e^{-\psi}$.
A continuity argument shows that $Q$ in fact stays below~$2e^{-\psi}$.

\begin{proof}[Proof of \autoref{thm:linear}(b)]
As in the proof of part~(a), we may assume $v_0^\theta\neq0$. Let $K_*$ be as in \autoref{lem:bootstrap}, $\xi_{L_0}=\inf\{t<\tau_*:\norm{\Omega(t)}_{\rL^2}^2\ge L_0\}$, and $\eta_t=\mathbf 1_{\{t<\xi_{L_0}\wedge\tau_*\}}\frac{(K_*+1)\psi'(t)}{4\gamma}$ as well as~$N_t=\int_0^t\eta\rd W_s$.
By definition, we have
\begin{equation}\label{eq:bound-of-eta-sq}
    \int_0^\infty\eta^2\rd t\le\frac{(K_*+1)^2}{48\gamma^2} .
\end{equation}
Novikov's criterion implies that $\frac{\rd\mathbb Q}{\rd\bP}=\exp(-N_\infty-\frac12\int_0^\infty\eta^2\rd t)$ defines a probability measure $\mathbb Q$ equivalent to $\bP$, and Girsanov's theorem yields that $W+\int_0^\cdot\eta\rd s$ is a Brownian motion under $\mathbb Q$. 
Therefore,
\[
    \widetilde M_t=M_t+\int_0^t\gamma\eta\rd s,\quad\text{with}\quad4\widetilde M_t=4M_t+(K_*+1)\psi(t)\quad\text{for }t\le\xi_{L_0},\ t<\tau_*,
\]
is a local martingale under $\mathbb Q$ with quadratic variation $A$. 
This allows us to apply \autoref{lem:maximal} under~$\mathbb Q$ with $\lambda=1$, showing that the event $\mathcal G=\bigl\{\sup_{t<\tau_*}\bigl(4\widetilde M_t-A_t\bigr)<\log\tfrac32\bigr\}$ satisfies $\mathbb Q(\mathcal G)\ge1-\bigl(\tfrac23\bigr)^{1/8}$.

We claim that $\tau_*=\infty$ a.s.\ on $\mathcal G$. 
To show this, let $t_1<\tau_*$ be such that $Q\le2e^{-\psi}$ on $[0,t_1]$.
Thanks to $Q_0=1$, this holds for small $t_1$.
From \autoref{lem:bootstrap}, we obtain the bound $\norm\Omega_{\rL^2}^2\le L_0-1$ on $[0,t_1]$, so that $t_1<\xi_{L_0}$, and $I\le K_*\psi$.
Consequently, on $\mathcal G$, we get
\[
    \log Q_t=4\widetilde M_t-(K_*+1)\psi(t)-2A_t+I_t\le\log\tfrac32-A_t-\psi(t)\le\log\tfrac32-\psi(t) \quad \text{for } t\le t_1.
\]
Equivalently, we have $Q_t\le\frac32e^{-\psi(t)}$. 
Let now $T_*$ be, on $\mathcal G$, the supremum of all $t_1<\tau_*$ such that~$Q\le2e^{-\psi}$ on $[0,t_1]$.
Again, $Q_0=1$ implies that $T_*>0$.
If $T_*<\tau_*$, then $Q_{T_*}=2e^{-\psi(T_*)}$ by continuity, which contradicts the bound $Q\le\frac32e^{-\psi}$ on $[0,T_*]$, obtained above with $t_1=T_*$.
As a consequence, $Q\le2e^{-\psi}$ on all of $[0,\tau_*)$. 
Plugging this bound into~\eqref{eq:envelope}, we get
\[
    \norm{V^2}_{\rL^2}^2\le\norm{V_0^2}_{\rL^2}^2\,Q\le2\norm{V_0^2}_{\rL^2}^2 \quad \text{and} \quad \norm\Omega_{\rL^2}^2\le\norm{\Omega_0}_{\rL^2}^2+\frac{\norm{V_0^2}_{\rL^2}^2}{2\nu^2}\sup Q\le L_0-1 \quad \text{on } [0,\tau_*).
\]
This shows that $\norm{V^2}_{\rL^2}^2+\norm\Omega_{\rL^2}^2$ is bounded on $[0,\tau_*)$, so \autoref{lem:continuation} gives $\tau_*=\infty$ a.s.\ on $\mathcal G$, as claimed.

It remains to bound $\bP(\mathcal G)$ from below. By the Cauchy--Schwarz inequality, we have
\begin{equation}\label{eq:est-of-measure-Q}
    \mathbb Q(\mathcal G)=\E\Bigl[\frac{\rd\mathbb Q}{\rd\bP}\mathbf 1_{\mathcal G}\Bigr]\le\Bigl(\E\Bigl[\Bigl(\frac{\rd\mathbb Q}{\rd\bP}\Bigr)^2\Bigr]\Bigr)^{1/2}\bP(\mathcal G)^{1/2}.
\end{equation}
We write $(\frac{\rd\mathbb Q}{\rd\bP})^2=\exp(-2N_\infty-2\int_0^\infty\eta^2\rd t)\exp(\int_0^\infty\eta^2\rd t)$, where $\exp(-2N_\infty-2\int_0^\infty\eta^2\rd t)$ is the terminal value of the stochastic exponential of $-2N$, a positive supermartingale with initial value one, so its expectation is at most one, and the second factor is bounded by~\eqref{eq:bound-of-eta-sq}. 
Thus, we have
\[
    \E\Bigl[\Bigl(\frac{\rd\mathbb Q}{\rd\bP}\Bigr)^2\Bigr]\le\exp\Bigl(\frac{(K_*+1)^2}{48\gamma^2}\Bigr).
\]
Inserting this back into~\eqref{eq:est-of-measure-Q}, we conclude $\bP(\tau_*=\infty)\ge\bP(\mathcal G)\ge(1-(\frac23)^{1/8})^2\exp(-\frac{(K_*+1)^2}{48\gamma^2})$, which is the assertion with $p_*=(1-(\frac23)^{1/8})^2$ and $C=\frac{(K_*+1)^2}{48}$.
\end{proof}

\section{Proof of \autoref{thm:path}}\label{sec:proof-path}

In this section, we prove \autoref{thm:path}.
Here we need the solutions for all $\gamma>0$ at once, but the maximal solution of~\eqref{eq:model} is only unique up to a null set depending on $\gamma$.
We therefore construct the solutions path by path.
For every continuous path of $W$ and every $\gamma>0$ the transformed system~\eqref{eq:transformed} is a semilinear parabolic system with the continuous coefficient $\mathcal E^2$, so it has a unique maximal solution $(b,\bar w)\in\rC([0,\tau_*);\Hax2)\cap\rL^2_{\rm loc}([0,\tau_*);\Hax3)$, which blows up in $\rH^2$ if~$\tau_*<\infty$.
This solution is adapted, and by \autoref{lem:transform}, for each fixed $\gamma$, $v=b+\mathcal E\bar w$ agrees a.s.\ with the maximal solution of~\eqref{eq:model}.
Since $\mathcal E$ is bounded on bounded time intervals, the estimates of \autoref{sec:pathwise} hold for every path, and by the proof of \autoref{lem:continuation}, the solution can only blow up if~$\norm{V^2}_{\rL^2}$ or $\norm\Omega_{\rL^2}$ becomes unbounded.

For part~(a) we control all large $\gamma$ simultaneously by a Borel--Cantelli argument.
For part~(b) we use that the swirl enters the equation for $b$ only through the term $\mathcal E^2\cB(\bar w)$, and that $\int_0^\infty\mathcal E^4\rd t$ tends to zero as $\gamma\to\infty$, so that $b$ approaches the flow without swirl.

The key stochastic ingredient in both proofs is the following version of \autoref{lem:maximal}, which holds uniformly for all noise strengths in a dyadic block $[B,2B]$, at the price of a smaller exponent.

\begin{lem}\label{lem:allbeta}
Let $\lambda>0$, $B>0$, and $R\ge1$. Then, it holds that
\[
    \bP\Bigl(\sup_{B\le\gamma\le2B}\ \sup_{t\ge0}e^{4\gamma W_t-\lambda\gamma^2t}\ge R\Bigr)\le R^{-\lambda/32} .
\]
In particular, a.s., for every $\eps>0$, we have $\sup_{t\ge0}e^{4\gamma W_t-\lambda\gamma^2t}\le\gamma^\eps$ for all sufficiently large $\gamma$.
\end{lem}
\begin{proof}
Let $B\le\gamma\le2B$. 
If $W_t\ge0$, then $4\gamma W_t-\lambda\gamma^2t\le8BW_t-\lambda B^2t$, and if $W_t<0$, the left-hand side is negative. 
For $\kappa=\lambda/32$, invoking that $\langle8\kappa BW\rangle_t=64\kappa^2B^2t$ and $32\kappa^2=\kappa\lambda$, we find that the process $\exp(\kappa(8BW_t-\lambda B^2t))$ is the stochastic exponential of $8\kappa BW$.
Thus, it is a positive martingale with initial value one.
In view of $R\ge1$, the event in the claim is contained in~$\{\sup_{t\ge0}\exp(\kappa(8BW_t-\lambda B^2t))\ge R^\kappa\}$, whose probability is at most $R^{-\kappa}$ by the maximal inequality. 
This shows the first claim of the lemma.

For the second we consider $k\in\N$ and apply the first claim with $B=2^n$ and $R=2^{n/k}$. 
As the probabilities $2^{-n\lambda/(32k)}$ are summable in $n$, the Borel--Cantelli lemma implies that, a.s.\ for all large $n$ and all $\gamma\in[2^n,2^{n+1}]$, the supremum is smaller than $2^{n/k}\le\gamma^{1/k}$. 
Thus, for each $k$ a.s.,~$\sup_{t\ge0}e^{4\gamma W_t-\lambda\gamma^2t}\le\gamma^{1/k}$ for all sufficiently large $\gamma$, and thus a.s.\ simultaneously for all $k \in \N$.
On this event, given $\eps>0$, we choose $k$ with $1/k\le\eps$ and use $\gamma^{1/k}\le\gamma^\eps$ for $\gamma\ge1$, completing the proof of the second claim.
\end{proof}

With \autoref{lem:allbeta} at hand, we prove \autoref{thm:path}(a).
We first choose the random threshold $B_*$ by the Borel--Cantelli lemma, independently of $\gamma$ and $v_0$. Then, we argue for every $\gamma\ge B_*$ as in the proof of \autoref{thm:linear}(a).

\begin{proof}[Proof of \autoref{thm:path}(a)]
Let $L_\gamma=(\delta\gamma^2/c_*)^{3/2}$.
As long as $\norm\Omega_{\rL^2}^2\le L_\gamma$, we have $c_*\norm\Omega_{\rL^2}^{4/3}\le\delta\gamma^2$, which in turn implies $Q_t\le e^{4\gamma W_t-(2-\delta)\gamma^2t}$.
\autoref{lem:envelope} then gives
\begin{equation}\label{eq:path}
    \norm{V(t)^2}_{\rL^2}^2\le\norm{V_0^2}_{\rL^2}^2\,e^{4\gamma W_t-(2-\delta)\gamma^2t}\quad \text{and} \quad \norm{\Omega(t)}_{\rL^2}^2\le\norm{\Omega_0}_{\rL^2}^2+\frac{\norm{V_0^2}_{\rL^2}^2}{2\nu^2}\sup_{s\le t}e^{4\gamma W_s-(2-\delta)\gamma^2s} .
\end{equation}
From~\eqref{eq:sensor} and \autoref{lem:axi}, we deduce that $\norm{\Omega_0}_{\rL^2}^2\le\norm{\Delta b_0}_{\rL^2}^2\le\norm{v_0}_{\rH^2}^2\le\Theta^2$.
Moreover, the embedding $\rH^2\hookrightarrow\rL^\infty$ and \autoref{lem:axi}(i) yield $\norm{V_0^2}_{\rL^2}^2\le\norm{v_0^\theta}_{\rL^\infty}^2\norm{v_0^\theta/r}_{\rL^2}^2\le C_0\Theta^4$.
We may assume $\Theta>0$, and let $R_B=2\nu^2(L_B-\Theta^2)/(C_0\Theta^4)$. 
By definition, $L_B=(\delta/c_*)^{3/2}B^3$, so we have~$R_B\ge cB^3\ge1$ for all $B\ge B_0$, with constants $c,B_0>0$.
\autoref{lem:allbeta} with $\lambda=2-\delta$ implies that the events
\[
    \mathcal A_n=\Bigl\{\sup_{2^n\le\gamma\le2^{n+1}}\ \sup_{t\ge0}e^{4\gamma W_t-(2-\delta)\gamma^2t}\ge R_{2^n}\Bigr\}
\]
satisfy $\bP(\mathcal A_n)\le R_{2^n}^{-(2-\delta)/32}\le C2^{-3n(2-\delta)/32}$ for $2^n\ge B_0$.
These probabilities are summable, so by the Borel--Cantelli lemma, a.s., there is $n_0$ with $2^{n_0}\ge B_0$ such that $\mathcal A_n$ does not occur for $n\ge n_0$. 
We set $B_*=2^{n_0}$. 
Note that the events $\mathcal A_n$ depend only on $W$, and not on $\gamma$ or $v_0$.

Let $\gamma\ge B_*$, which yields that $\gamma\in[2^n,2^{n+1}]$ for some $n\ge n_0$, let $B=2^n$, and let $v_0\in\Hax2$ with $\norm{v_0}_{\rH^2}\le\Theta$.
Let also $\xi=\inf\{t<\tau_*:\norm{\Omega(t)}_{\rL^2}^2\ge L_B\}$. 
Thanks to $L_B\le L_\gamma$,~\eqref{eq:path} holds on~$[0,\xi]\cap[0,\tau_*)$.
Since $\mathcal A_n$ does not occur, this results in the strict inequality
\[
    \norm{\Omega(t)}_{\rL^2}^2<\Theta^2+\frac{C_0\Theta^4R_B}{2\nu^2}=L_B\quad\text{for }t\in[0,\xi]\cap[0,\tau_*) .
\]
If $\xi<\tau_*$, then $\norm{\Omega(\xi)}_{\rL^2}^2=L_B$ by continuity, which is impossible.
Consequently, $\norm\Omega_{\rL^2}^2<L_B$ on $[0,\tau_*)$, and~\eqref{eq:path} holds on all of $[0,\tau_*)$. 
In particular, $\norm{V^2}_{\rL^2}^2+\norm\Omega_{\rL^2}^2$ is bounded on bounded subintervals of $[0,\tau_*)$, so the solution is global by the pathwise form of \autoref{lem:continuation}, and the first bound in~\eqref{eq:path} is~\eqref{eq:decay}.
\end{proof}

Finally, we prove \autoref{thm:path}(b).
In~\eqref{eq:transformed}, the swirl acts on the meridional part only through the term $\mathcal E^2\cB(\bar w)$, so the distance of $b$ to the flow without swirl is controlled by $\int_0^\infty\mathcal E_t^4\rd t$.
By \autoref{lem:allbeta}, this integral tends to zero as $\gamma\to\infty$, and the swirl $v^\theta=\mathcal E\bar v^\theta$ itself becomes small after an initial layer of width of order $\gamma^{-2}$, which is why we restrict to times $t\ge t_*>0$.

\begin{proof}[Proof of \autoref{thm:path}(b)]
Because of $\mathcal E_t^4=\exp(4\gamma W_t-2\gamma^2t)$, we use one half of the damping to bound the exponential by its supremum and the other half for the time integral:
By \autoref{lem:allbeta} with $\lambda=1$, a.s., for every $\eps>0$ and all sufficiently large $\gamma$, we have the estimate
\begin{equation}\label{eq:E4}
    \int_0^\infty\mathcal E_t^4\rd t\le\Bigl(\sup_{s\ge0}e^{4\gamma W_s-\gamma^2s}\Bigr)\int_0^\infty e^{-\gamma^2t}\rd t\le\gamma^\eps\cdot\gamma^{-2} .
\end{equation}
Let now $w^0$ be the solution of the second equation in~\eqref{eq:transformed} with $b^0$ in place of $b$ and with initial value~$w_0$.
The pair $U^0=(b^0,w^0)$ solves~\eqref{eq:transformed} with $\mathcal E$ replaced by zero. 
It is classical, see~\cite{Lad:68,UY:68}, that~$b^0$ is global and bounded in $\rH^2$ on $[0,T]$, while for $w^0$, this follows from the linearity of the equation.

Let $U=(b,\bar w)$, and consider the times $t<\tau_*\wedge T$ up to which $\norm{U-U^0}_{\rH^2}\le1$, so that~$\norm U_{\rH^2}\le C_T$.
The difference satisfies $\del_t(U-U^0)=\nu\Delta(U-U^0)-G$, where $G$ consists of the term $\mathcal E^2\cB(\bar w)$ in the first component and of terms which, by bilinearity, contain one factor of~$U-U^0$ and one factor of $U$ or $U^0$.
The bilinear estimate in the proof of \autoref{prop:local} yields~$\norm G_{\rH^1}\le C_T(\norm{U-U^0}_{\rH^2}+\mathcal E^2)$.
As in the proof of \autoref{lem:continuation}, we take the $\rH^2$-inner product with~$U-U^0$, use $|(G,U-U^0)_{\rH^2}|\le\norm G_{\rH^1}\norm{U-U^0}_{\rH^3}$, and absorb $\norm{\nabla(U-U^0)}_{\rH^2}$ by the viscous term.
This gives $\frac{\rd}{\rd t}\norm{U-U^0}_{\rH^2}^2\le C_T\norm{U-U^0}_{\rH^2}^2+C_T\mathcal E^4$.
Since $U(0)=U^0(0)$, this leads to
\begin{equation}\label{eq:est-of-diff}
    \norm{U(t)-U^0(t)}_{\rH^2}^2\le C_Te^{C_TT}\int_0^T\mathcal E^4\rd s\le C_T'\gamma^{-2+\eps} .
\end{equation}
For large $\gamma$ this is smaller than one, so the bound holds on $[0,\tau_*\wedge T)$.
Since $(b,\bar w)$ blows up in~$\rH^2$ if~$\tau_*<\infty$, we obtain $\tau_*>T$.
Combining~\eqref{eq:est-of-diff} with $v-b^0=(b-b^0)+\mathcal E\bar w$ and $\norm{\bar w}_{\rH^2}\le C_T$ on~$[0,T]$, we get
\[
    \norm{v(t)-b^0(t)}_{\rH^2}\le \norm{U(t)-U^0(t)}_{\rH^2}+C_T\mathcal E_t\le C_T\gamma^{-1+\eps/2}+C_T\mathcal E_t \quad \text{for }t\le T .
\]
The same splitting of the exponent as in~\eqref{eq:E4} yields $\mathcal E_t^4\le\gamma^\eps e^{-\gamma^2t}\le\gamma^\eps e^{-\gamma^2t_*}$ for $t\ge t_*$. 
In total, the right-hand side tends to zero uniformly on $[t_*,T]$ as $\gamma\to\infty$. 
Note that the restriction to $t_*>0$ is necessary due to $v(0)-b^0(0)=w_0$.
\end{proof}

\section{Proof of \autoref{thm:weak}}\label{sec:proof-weak}

In this section, we prove \autoref{thm:weak}.
If $\gamma$ depends on the solution, \autoref{lem:envelope} does not suffice: 
The damping rate $2\gamma^2$ in the exponent of $Q$ grows with the inflow or the swirl, and it cannot be compared directly with the growth rate $c_*\norm\Omega_{\rL^2}^{4/3}$ caused by the vortex stretching.
We therefore follow the deterministic regularity criteria~\cite{CFZ:17,LZ:17,Wei:16} and estimate $\Omega$ together with a rescaled version of $\omega^r/r$, where $\omega^r=-\del_zv^\theta$ is the radial component of the vorticity.
In the deterministic setting, these estimates are closed by assuming that the circulation $rv^\theta$ is small near the axis, for instance~$|rv^\theta|\le C|\log r|^{-\sigma}$ as in~\cite{QSZ:15,Wei:16,Pal:26}.
Here, the noise produces this smallness.
In part~(a), a weighted maximum principle yields such a bound with $\sigma>2$, see \autoref{lem:weight}, and a logarithmic Hardy inequality, see \autoref{lem:hardy}, then closes the estimates.
In part~(b), an estimate for the truncated circulation, see \autoref{lem:radius}, plays the same role.
As before, all computations are carried out for~$t>0$, where the solution is smooth by \autoref{lem:smooth}, and extend to $t=0$ by continuity.

We begin with the proof of \autoref{thm:weak}(a).
Thus, until the end of this proof, $\gamma=g(s)$ with~$s(t)=\norm{v^r_-(t)}_{\rL^\infty}$, where $g$ satisfies~\eqref{eq:domination-inf}.
As a first step, we modify the transformation of \autoref{lem:transform} so that a part of the damping remains in the equation for the swirl, which is what the weighted maximum principle in \autoref{lem:weight} requires.
For this purpose we use~\eqref{eq:domination-inf} to fix~$\alpha\in(0,\frac12)$,~$\sigma>2$, and $\eps_0>0$ such that
\begin{equation}\label{eq:W-choice}
    \alpha\,g(s)^2\ge\Bigl(\frac\sigma{8\nu}+\eps_0\Bigr)\frac{s^2}{\log(e+s)}\quad\text{for all sufficiently large }s .
\end{equation}
Moreover, we set $\tilde v^\theta=e^{-\alpha A}\bar v^\theta$ and $\mu_t=\mathcal E_t^2e^{2\alpha A_t}=\exp\bigl(2M_t-(1-2\alpha)A_t\bigr)$, so that $v^\theta=\mathcal E\,\bar v^\theta=\mu^{1/2}\tilde v^\theta$.
Since $e^{-\alpha A}$ does not depend on $x$ and $\frac{\rd}{\rd t}e^{-\alpha A}=-\alpha\gamma^2e^{-\alpha A}$, multiplying~\eqref{eq:ubar} by $e^{-\alpha A}$ gives
\begin{equation}\label{eq:W-U}
    \del_t\tilde v^\theta+b\cdot\nabla \tilde v^\theta+\frac{v^r}r\tilde v^\theta=\nu\Bigl(\Delta-\frac1{r^2}\Bigr)\tilde v^\theta-\alpha\gamma^2\tilde v^\theta .
\end{equation}
\autoref{lem:maximal} with $\lambda=2(1-2\alpha)$ shows that $\mu_*=\sup_{t<\tau_*}\mu_t<\infty$ a.s.
Thus, the part $\alpha\gamma^2$ of the damping rate $\frac12\gamma^2$ is kept in the equation for $\tilde v^\theta$, while the remaining part ensures that the factor $\mu$, which relates $\tilde v^\theta$ to $v^\theta$, stays bounded.

Next, we show that the damping term $-\alpha\gamma^2\tilde v^\theta$ in~\eqref{eq:W-U}, which by~\eqref{eq:W-choice} grows with the maximal inflow, makes the rescaled circulation $r\tilde v^\theta$ logarithmically small near the axis.
To this end, we apply the maximum principle to $h\tilde v^\theta$, with a weight $h$ which behaves like $r|\log r|^\sigma$ near the axis.
More precisely, let $r_1=e^{-(\sigma+1)}$, and fix a smooth, positive, nondecreasing function $h$ on $(0,\infty)$ with~$h(r)=r\,|\log r|^\sigma$ for $r\le r_1$, $h$ constant for $r\ge2r_1$, and $\chi(r):=\frac{rh'(r)}{h(r)}\in[0,1]$.
Such a function exists, because $\chi=1-\sigma/|\log r|\in[0,1)$ for $r\le r_1$, so that it suffices to continue~$\chi$ smoothly to zero on $[r_1,2r_1]$ and to integrate $h'/h=\chi/r$.
The following lemma shows that $h\tilde v^\theta$ stays bounded on bounded time intervals.

\begin{lem}\label{lem:weight}
For every $T<\infty$, a.s., it holds that
\begin{equation}\label{eq:W-bound}
    \sup_{t<T\wedge\tau_*}\norm{h\,\tilde v^\theta(t)}_{\rL^\infty}\le C_T ,
\end{equation}
where $C_T$ depends only on $T$, $\nu$, $g$, and $\norm{v_0}_{\rH^2}$. 
In particular, we have $|\tilde v^\theta|\le C_Tr^{-1}|\log r|^{-\sigma}$ for~$r\le r_1$.
\end{lem}
\begin{proof}
Since $h$ depends only on $r$ and $h'=\chi h/r$, we have $b\cdot\nabla h=v^rh'=\chi\frac{v^r}rh$, and differentiating $h'/h=\chi/r$ shows that $\Delta h=h''+\frac{h'}r=(\frac{\chi'}r+\frac{\chi^2}{r^2})h$.
Hence, $X=h\tilde v^\theta$ satisfies~$\Delta X-\frac{2\chi}r\del_rX=h\Delta\tilde v^\theta+(\frac{\chi'}r-\frac{\chi^2}{r^2})X$, where the drift term $-\frac{2\chi}r\del_rX$ cancels the mixed term~$2h'\del_r\tilde v^\theta$.
Multiplying~\eqref{eq:W-U} by $h$ gives
\begin{equation}\label{eq:W-X}
    \del_tX+b\cdot\nabla X=\nu\Bigl(\Delta X-\frac{2\chi}r\del_rX\Bigr)+PX,\quad \text{where } P=-(1-\chi)\frac{v^r}r+\nu\Bigl(\frac{\chi^2-1}{r^2}-\frac{\chi'}r\Bigr)-\alpha\gamma^2 .
\end{equation}
We claim that $P\le C$ with a constant depending only on $\nu$ and $g$.
For $r\ge r_1$ the second term in $P$ is bounded, since $\chi^2\le1$ and $\chi'$ vanishes for $r\ge2r_1$, and $-(1-\chi)v^r/r\le s/r_1$.
Hence,~$P\le s/r_1+C-\alpha g(s)^2$, which is bounded from above, since $g(s)^2/s\to\infty$ by~\eqref{eq:W-choice}.
For~$r<r_1$ we have $1-\chi=\sigma/|\log r|$ and $\chi'=-\sigma r^{-1}|\log r|^{-2}$.
Together with $-(1-\chi)v^r/r\le\frac\sigma{|\log r|}\frac sr$, this implies
\[
    P+\alpha\gamma^2\le\frac\sigma{|\log r|}\biggl(\frac sr-\frac\nu{r^2}\Bigl(2-\frac{\sigma+1}{|\log r|}\Bigr)\biggr)=:\Pi(r,s).
\]
The choice of $r_1$ yields that $2-(\sigma+1)/|\log r|\ge1$ for $0<r\le r_1$.
For bounded $s$, using the elementary estimate $s/r-\nu/r^2\le s^2/(4\nu)$, we find that $\Pi$ is bounded from above. 

For large $s$ we distinguish three ranges of $r$, with a small $\eps>0$.
In the first two ranges, we drop the negative term in $\Pi$, so that $\Pi\le\sigma s/(r|\log r|)$.
If $r\ge s^{-1/2}$, then $s/r\le s^{3/2}$ and $|\log r|\ge1$, so we get $\Pi\le\sigma s^{3/2}$.
If $(\eps s)^{-1}<r<s^{-1/2}$, then $|\log r|\ge\frac12\log s$ and $s/r<\eps s^2$, which implies~$\Pi\le2\sigma\eps s^2/\log s$.
Finally, if $r\le(\eps s)^{-1}$, then $|\log r|\ge\log(\eps s)$.
Since $sx-\nu cx^2\le s^2/(4\nu c)$ for all $x>0$ and $c>0$, with equality at $x=s/(2\nu c)$, we may apply this with $x=1/r$ and~$c=2-(\sigma+1)/|\log r|$ to obtain
\[
    \Pi\le\frac\sigma{\log(\eps s)}\cdot\frac{s^2}{4\nu}\Bigl(2-\frac{\sigma+1}{\log(\eps s)}\Bigr)^{-1}=\Bigl(\frac\sigma{8\nu}+o(1)\Bigr)\frac{s^2}{\log s}\quad\text{as }s\to\infty ,
\]
where we used that $\log(\eps s)/\log s\to1$ and the last factor tends to $\frac12$.
Since $s^{3/2}=o(s^2/\log s)$ and~$\log(e+s)/\log s\to1$, choosing $\eps$ with $2\sigma\eps<\eps_0$ gives $\Pi\le\alpha g(s)^2+C$ for all $r<r_1$ by~\eqref{eq:W-choice}, which proves the claim.

From the boundedness of $\tilde v^\theta$ and $h(r)\to0$ as $r\to0$,  we deduce that $X$ vanishes on the axis, and~$X(t)\to0$ at infinity. Hence, $\norm{X(t)}_{\rL^\infty}$ is attained at points with $r>0$, where~\eqref{eq:W-X} has smooth coefficients, and the maximum principle gives $\norm{X(t)}_{\rL^\infty}\le e^{Ct}\norm{X(0)}_{\rL^\infty}\le e^{Ct}\norm h_{\rL^\infty}\norm{v_0^\theta}_{\rL^\infty}$.
\end{proof}

Next, we derive the equations for the two vorticity quantities, namely $\Omega$ and $J=-\del_z(\tilde v^\theta/r)$, which for $\gamma=0$ is the quantity $\omega^r/r$ of~\cite{LZ:17,Wei:16,Pal:26}, and the corresponding energy inequalities.
From~\eqref{eq:W-U} and~\eqref{eq:A-L}, we deduce that $(\del_t+b\cdot\nabla-\nu(\Delta+(2/r)\del_r))(\tilde v^\theta/r)=-(2v^r/r+\alpha\gamma^2)\tilde v^\theta/r$, to which we then apply $-\del_z$.
Since $b$ depends on $z$, the transport term produces the additional terms~$(\del_zv^r)\del_r(\tilde v^\theta/r)+(\del_zv^z)\del_z(\tilde v^\theta/r)$ on the right-hand side.
Using $\del_zv^r=r\del_z(v^r/r)$ and $\mdiv b=0$ in the form $\del_zv^z=-2v^r/r-r\del_r(v^r/r)$, the terms with $(v^r/r)J$ cancel, and we obtain
\begin{equation}\label{eq:W-J}
    \del_tJ+b\cdot\nabla J-\nu\Bigl(\Delta+\frac2r\del_r\Bigr)J=\Bigl(\del_r\tilde v^\theta+\frac{\tilde v^\theta}r\Bigr)\del_z\frac{v^r}r-\del_z\tilde v^\theta\,\del_r\frac{v^r}r-\alpha\gamma^2J.
\end{equation}
For $\Omega$ we invoke~\eqref{eq:Omega} and use  $\mathcal E^2\del_z((\bar v^\theta/r)^2)=\mu\,\del_z((\tilde v^\theta/r)^2)=-2\mu(\tilde v^\theta/r)J$ to infer that
\begin{equation}\label{eq:W-Om}
    \del_t\Omega+b\cdot\nabla\Omega-\nu\Bigl(\Delta+\frac2r\del_r\Bigr)\Omega=-2\mu\,\frac{\tilde v^\theta}r\,J.
\end{equation}
We test~\eqref{eq:W-J} with $J$ and~\eqref{eq:W-Om} with $\Omega$.
The transport terms vanish, and by~\eqref{eq:A-ibp}, the terms with~$\Delta+(2/r)\del_r$ give $-\nu\norm{\nabla J}_{\rL^2}^2-2\pi\nu\int_\R J(0,z)^2\rd z$ and the analogous expression for $\Omega$, where the integrals over the axis are nonpositive.
The damping term in~\eqref{eq:W-J}, which stems from the part of the noise kept in~\eqref{eq:W-U}, gives $-\alpha\gamma^2\norm J_{\rL^2}^2\le0$.
In the first source term, we use $\rd x=2\pi r\rd r\rd z$ and~$r(\del_r\tilde v^\theta+\tilde v^\theta/r)=\del_r(r\tilde v^\theta)$, and we integrate by parts in $r$ in the first part and in $z$ in the second part.
Since $r\tilde v^\theta$ vanishes on the axis, there are no boundary terms, and we obtain
\begin{align*}
    &\quad \int J\Bigl(\Bigl(\del_r\tilde v^\theta+\frac{\tilde v^\theta}r\Bigr)\del_z\frac{v^r}r-\del_z\tilde v^\theta\,\del_r\frac{v^r}r\Bigr)\rd x\\
    &=2\pi\int_\R\int_0^\infty J\Bigl(\del_r(r\tilde v^\theta)\,\del_z\frac{v^r}r-\del_z(r\tilde v^\theta)\,\del_r\frac{v^r}r\Bigr)\rd r\rd z\\
    &=2\pi\int_\R\int_0^\infty r\tilde v^\theta\Bigl(\del_z\Bigl(J\,\del_r\frac{v^r}r\Bigr)-\del_r\Bigl(J\,\del_z\frac{v^r}r\Bigr)\Bigr)\rd r\rd z=\int\tilde v^\theta\Bigl(\del_r\frac{v^r}r\,\del_zJ-\del_z\frac{v^r}r\,\del_rJ\Bigr)\rd x ,
\end{align*}
where the mixed second derivatives of $v^r/r$ cancel in the last step.
Altogether, we get
\begin{equation}\label{eq:W-energy}
\begin{aligned}
    \frac12\frac{\rd}{\rd t}\norm J_{\rL^2}^2+\nu\norm{\nabla J}_{\rL^2}^2&\le\int \tilde v^\theta\Bigl(\del_r\frac{v^r}r\,\del_zJ-\del_z\frac{v^r}r\,\del_rJ\Bigr)\rd x\le\int|\tilde v^\theta|\Bigl|\nabla\frac{v^r}r\Bigr||\nabla J|\rd x , \quad \text{and}\\
    \frac12\frac{\rd}{\rd t}\norm\Omega_{\rL^2}^2+\nu\norm{\nabla\Omega}_{\rL^2}^2&\le2\int\mu\frac{|\tilde v^\theta|}r|J||\Omega|\rd x .
\end{aligned}
\end{equation}
To estimate the right-hand sides of~\eqref{eq:W-energy}, we combine \autoref{lem:weight}, by which $|\tilde v^\theta|$ is small compared with $(r|\log r|)^{-1}$ near the axis, with \autoref{lem:elliptic} and the following logarithmic Hardy inequality.

\begin{lem}\label{lem:hardy}
Let $0<r_0\le\frac14$. For every axisymmetric $\varphi\in\rH^1(\R^3)$ we have
\[
    \Bigl\|\mathbf 1_{\{r<r_0\}}\frac\varphi{r|\log r|}\Bigr\|_{\rL^2}\le2\norm{\nabla\varphi}_{\rL^2}+\frac 4{r_0}\norm\varphi_{\rL^2} .
\]
\end{lem}
\begin{proof}
Let $\zeta=\zeta(r)$ be a cutoff such that $\zeta=1$ for $r<r_0$, $\zeta=0$ for $r>2r_0$, and $|\zeta'|\le2/r_0$. From $\frac{\rd}{\rd r}|\log r|^{-1}=r^{-1}|\log r|^{-2}$ for $r<1$, together with an integration by parts in $r$ and the Cauchy--Schwarz inequality, it follows that
\begin{align*}
    \int\frac{(\zeta\varphi)^2}{r^2|\log r|^2}\rd x&=2\pi\int_\R\int_0^\infty(\zeta\varphi)^2\,\frac{\rd}{\rd r}\frac1{|\log r|}\rd r\rd z=-2\int\frac{\zeta\varphi\,\del_r(\zeta\varphi)}{r|\log r|}\rd x\\
    &\le2\Bigl\|\frac{\zeta\varphi}{r|\log r|}\Bigr\|_{\rL^2}\norm{\del_r(\zeta\varphi)}_{\rL^2} .
\end{align*}
Thus, the left-hand side of the asserted inequality is at most $2\norm{\del_r(\zeta\varphi)}_{\rL^2}\le2\norm{\nabla\varphi}_{\rL^2}+4r_0^{-1}\norm\varphi_{\rL^2}$. The computation is justified for smooth $\varphi$ and extends by density.
\end{proof}

We now combine \autoref{lem:weight}, \autoref{lem:hardy}, and the energy inequalities~\eqref{eq:W-energy} to prove \autoref{thm:weak}(a).
Near the axis, the smallness of $\tilde v^\theta$ allows us to absorb the right-hand sides of~\eqref{eq:W-energy} by the gradient terms.
Gronwall's inequality then bounds $\norm J_{\rL^2}^2+\norm\Omega_{\rL^2}^2$, and \autoref{lem:continuation} finally excludes blow-up.

\begin{proof}[Proof of \autoref{thm:weak}(a)]
Let $T<\infty$, and let $\eps>0$ be chosen below.
We fix a path on which~$\mu_*<\infty$ and~\eqref{eq:W-bound} hold, which is the case a.s.\ by \autoref{lem:maximal} and \autoref{lem:weight}.
In the following, $C$ denotes a constant which may depend on the path and on $T$, but not on $\eps$, and $C_\eps$ a constant which may in addition depend on $\eps$, and both may change from line to line.

By~\eqref{eq:W-bound}, we have $|\tilde v^\theta|\le C_T/h$ on $[0,T\wedge\tau_*)$.
For $r\le r_1$, where $h=r|\log r|^\sigma$, this gives~$r|\log r|\,|\tilde v^\theta|\le C_T|\log r|^{1-\sigma}$ and $r|\log r|^2\,|\tilde v^\theta|\le C_T|\log r|^{2-\sigma}$.
Thanks to $\sigma>2$, both right-hand sides tend to zero as $r\to0$, so that we can choose $r_\eps\in(0,r_1]$ such that they are at most $\eps$ for $r<r_\eps$.
For $r\ge r_\eps$ we have $h\ge h(r_\eps)>0$, because $h$ is nondecreasing.
Consequently, on~$[0,T\wedge\tau_*)$, we have
\begin{equation}\label{eq:est-of-coeffs}
    |\tilde v^\theta|\le\frac\eps{r|\log r|},\quad\frac{|\tilde v^\theta|}r\le\frac\eps{r^2|\log r|^2}\quad\text{for }r<r_\eps,\quad \text{and} \quad |\tilde v^\theta|+\frac{|\tilde v^\theta|}r\le C_\eps\quad\text{for }r\ge r_\eps .
\end{equation}
We split the right-hand sides of~\eqref{eq:W-energy} into the regions $\{r\ge r_\eps\}$ and $\{r<r_\eps\}$.
In the first region, the coefficients $|\tilde v^\theta|$ and $|\tilde v^\theta|/r$ are bounded by $C_\eps$ by~\eqref{eq:est-of-coeffs}, and we use $\norm{\nabla(v^r/r)}_{\rL^2}\le\norm\Omega_{\rL^2}$ from \autoref{lem:elliptic}.
In the second region, we apply \autoref{lem:hardy} with $r_0=r_\eps$ to $J$, to $\Omega$, and to $|\nabla(v^r/r)|$.
The latter is an axisymmetric function in $\rH^1$, and by \autoref{lem:elliptic}, it satisfies~$\norm{\nabla|\nabla(v^r/r)|}_{\rL^2}\le\norm{\nabla^2(v^r/r)}_{\rL^2}\le C\norm{\nabla\Omega}_{\rL^2}$.
In total, this gives
\begin{align*}
    \int|\tilde v^\theta|\Bigl|\nabla\frac{v^r}r\Bigr||\nabla J|\rd x
    &\le C_\eps\Bigl\|\nabla\frac{v^r}r\Bigr\|_{\rL^2}\norm{\nabla J}_{\rL^2}+\eps\Bigl\|\mathbf 1_{\{r<r_\eps\}}\frac{|\nabla(v^r/r)|}{r|\log r|}\Bigr\|_{\rL^2}\norm{\nabla J}_{\rL^2}\\
    &\le C_\eps\norm\Omega_{\rL^2}\norm{\nabla J}_{\rL^2}+C\eps\bigl(\norm{\nabla\Omega}_{\rL^2}+C_\eps\norm\Omega_{\rL^2}\bigr)\norm{\nabla J}_{\rL^2} ,\\
    \int\frac{|\tilde v^\theta|}r|J||\Omega|\rd x
    &\le C_\eps\norm J_{\rL^2}\norm\Omega_{\rL^2}+\eps\Bigl\|\mathbf 1_{\{r<r_\eps\}}\frac J{r|\log r|}\Bigr\|_{\rL^2}\Bigl\|\mathbf 1_{\{r<r_\eps\}}\frac\Omega{r|\log r|}\Bigr\|_{\rL^2}\\
    &\le C_\eps\norm J_{\rL^2}\norm\Omega_{\rL^2}+\eps\bigl(2\norm{\nabla J}_{\rL^2}+C_\eps\norm J_{\rL^2}\bigr)\bigl(2\norm{\nabla\Omega}_{\rL^2}+C_\eps\norm\Omega_{\rL^2}\bigr).
\end{align*}
We insert these bounds into~\eqref{eq:W-energy}, where we use $\mu\le\mu_*$ in the second inequality, choose $\eps$ so small, depending on $\nu$ and $\mu_*$, that the terms which are quadratic in the gradients are absorbed, and use Young's inequality for the others. 
This results in the estimate
\[
    \frac{\rd}{\rd t}\bigl(\norm J_{\rL^2}^2+\norm\Omega_{\rL^2}^2\bigr)+\nu\bigl(\norm{\nabla J}_{\rL^2}^2+\norm{\nabla\Omega}_{\rL^2}^2\bigr)\le C\bigl(\norm J_{\rL^2}^2+\norm\Omega_{\rL^2}^2\bigr)\quad\text{on }(0,T\wedge\tau_*).
\]
At $t=0$, we have $\norm{J(0)}_{\rL^2}=\norm{\del_z(v_0^\theta/r)}_{\rL^2}\le\frac12\norm{\Delta w_0}_{\rL^2}$ by \autoref{lem:axi}(ii) and $\norm{\Omega_0}_{\rL^2}\le\norm{\Delta b_0}_{\rL^2}$ by~\eqref{eq:sensor}.
Hence, Gronwall's inequality shows that $\norm\Omega_{\rL^2}^2$ is bounded on $[0,T\wedge\tau_*)$.
By~\eqref{eq:H}, we have~$\norm{\bar V^2}_{\rL^2}^2\le\norm{V_0^2}_{\rL^2}^2e^{I_t}$ with $I_t$ from~\eqref{eq:Q}, which is bounded as well, and so is $\norm{V^2}_{\rL^2}^2=\mathcal E^4\norm{\bar V^2}_{\rL^2}^2$, thanks to $\mathcal E^2=\mu e^{-2\alpha A}\le\mu_*$.
Thus, \autoref{lem:continuation} yields that $\bP(\tau_*\le T)=0$.
Finally, taking the union over $T\in\N$ proves the claim. 
\end{proof}

We now turn to \autoref{thm:weak}(b).
As in part~(a), we estimate $J$ and $\Omega$ by~\eqref{eq:W-energy}, and the main task is to control the coefficients $|\tilde v^\theta|$ and $|\tilde v^\theta|/r$ on the right-hand sides.
Since the amplitude now depends on the swirl instead of the inflow, the logarithmic bound of \autoref{lem:weight} is not available.
Instead, we use the following lemma, which shows that the truncated circulation $\min\{r,1\}\,\bar v^\theta$ grows at most like $e^{A/8}$, i.e., more slowly than the damping.

\begin{lem}\label{lem:radius}
For every $T<\infty$, a.s.\ there is a constant $C$, depending on the path, such that for all~$t<T\wedge\tau_*$, we have
\begin{equation}\label{eq:W-radius}
    |M_t|\le C+\tfrac1{16}A_t\quad\text{and}\quad\norm{\min\{r,1\}\,\bar v^\theta(t)}_{\rL^\infty}\le C\,e^{A_t/8} .
\end{equation}
\end{lem}
\begin{proof}
First, we derive the bound for $M$ and show by an energy estimate that $\norm b_{\rL^2}$ grows at most like~$e^{A/8}$.
Let $\varrho=\norm w_{\rL^2}^2/(1+\norm v_{\rL^2}^2)\in[0,1]$.
Using $(\cB(v),v)_{\rL^2}=0$ by $\mdiv v=0$ and~$(v,w)_{\rL^2}=\norm w_{\rL^2}^2$ together with It\^o's formula for~\eqref{eq:model}, we get
\[
    \rd\norm v_{\rL^2}^2=\bigl(-2\nu\norm{\nabla v}_{\rL^2}^2+\gamma^2\norm w_{\rL^2}^2\bigr)\rd t+2\gamma\norm w_{\rL^2}^2\rd W_t .
\]
Next, we apply It\^o's formula to the logarithm, where the quadratic variation $4\gamma^2\norm w_{\rL^2}^4\rd t$ of the martingale part contributes the term $-2\gamma^2\varrho^2\rd t$.
Dropping the viscous term, and using $\varrho-2\varrho^2\le\frac18$ and $\rd A=\gamma^2\rd t$, we obtain
\[
    \rd\log\bigl(1+\norm v_{\rL^2}^2\bigr)\le(\varrho-2\varrho^2)\gamma^2\rd t+2\varrho\gamma\rd W_t\le\tfrac18\rd A+\rd \widehat M,\quad \text{with} \quad  \widehat M_t=\int_0^t2\varrho\gamma\rd W_s,\quad \langle \widehat M\rangle\le4A .
\]
As in the proof of \autoref{lem:maximal}, for every $\vartheta>0$ the processes $\exp(\vartheta \widehat M-\frac12\vartheta^2\langle \widehat M\rangle)$ and $\exp(\pm\vartheta M-\frac12\vartheta^2A)$ are positive supermartingales up to $\tau_n$, so that $\widehat M-\frac12\vartheta\langle \widehat M\rangle$ and $\pm M-\frac12\vartheta A$ are a.s.\ bounded from above on $[0,\tau_*)$.
With $\vartheta=\frac1{16}$ and $\vartheta=\frac18$, respectively, we obtain $\widehat M\le C+\frac18A$ and the first bound in~\eqref{eq:W-radius}.
Integrating the inequality for the logarithm then gives
\[
    \log\bigl(1+\norm{v(t)}_{\rL^2}^2\bigr)\le\log\bigl(1+\norm{v_0}_{\rL^2}^2\bigr)+\tfrac18A_t+\widehat M_t\le C+\tfrac14A_t ,
\]
and since $\norm{b}_{\rL^2}\le\norm{v}_{\rL^2}$, it follows that
\begin{equation}\label{eq:W-b}
 \norm{b(t)}_{\rL^2}\le C\,e^{A_t/8}\quad\text{for all }t<\tau_* .
\end{equation}

Second, we convert~\eqref{eq:W-b} into the bound for $\min\{r,1\}\,\bar v^\theta$ by a comparison argument for the circulation.
Let $\bar\Gamma=r\bar v^\theta$. Multiplying~\eqref{eq:ubar} by $r$ and using $b\cdot\nabla r=v^r$ and $(\Delta-\frac2r\del_r)(r\bar v^\theta)=r(\Delta-\frac1{r^2})\bar v^\theta$, we find that $\bar\Gamma$ solves the circulation equation $\del_t\bar\Gamma+b\cdot\nabla\bar\Gamma=\nu(\Delta-\frac2r\del_r)\bar\Gamma$.
We compare $\bar\Gamma$ with the barrier $\kappa_0r$, where $\kappa_0=1+\norm{v_0^\theta}_{\rL^\infty}$, so that $|\bar\Gamma(0)|=r|v_0^\theta|\le\kappa_0r$ by $\mathcal E_0=1$.
To this end, we write the circulation equation as $(\del_t+\tilde b\cdot\nabla-\nu\Delta)\bar\Gamma=0$ with the drift $\tilde b=b+2\nu r^{-1}\bfe_r$, which is divergence-free for $r>0$ due to $\mdiv(r^{-1}\bfe_r)=0$.
Thanks to $\tilde b\cdot\nabla r=v^r+2\nu/r$ and $\Delta r=r^{-1}$, we find that $\kappa_0r$ satisfies
\[
    (\del_t+\tilde b\cdot\nabla-\nu\Delta)(\kappa_0r)=\kappa_0\Bigl(v^r+\frac\nu r\Bigr)\ge-\kappa_0v^r_- .
\]
Thus, it is a supersolution up to an error caused by the inflow $v^r_-$.
Consequently, we get the inequality~$(\del_t+\tilde b\cdot\nabla-\nu\Delta)(\pm\bar\Gamma-\kappa_0r)\le\kappa_0v^r_-$, and the positive parts $\Gamma_\pm=(\pm\bar\Gamma-\kappa_0r)_+$ are weak subsolutions with $(\del_t+\tilde b\cdot\nabla-\nu\Delta)\Gamma_\pm\le\kappa_0v^r_-$ and $\Gamma_\pm(0)=0$.

Let $T'<T\wedge\tau_*$. Since $\bar w$ is continuous on $[0,T']$ with values in $\rH^2$ and vanishes on the axis, $\bar v^\theta$ tends to zero near the axis and at infinity, uniformly on $[0,T']$. 
Thus, $\Gamma_\pm$ vanish outside a bounded cylindrical shell $\mathcal C$ around the axis.
For the evolution $\mathcal T(t,s)$ of $\del_t+\tilde b\cdot\nabla-\nu\Delta$ on $\mathcal C$ with Dirichlet boundary conditions, the comparison principle on $\mathcal C$ then yields
\[
    \Gamma_\pm(t)\le\kappa_0\int_0^t\mathcal T(t,s)\,v^r_-(s)\rd s .
\]
It remains to bound $\mathcal T(t,s)$ from $\rL^2$ to $\rL^\infty$, which we do by duality.
The adjoint evolution solves the time-reversed equation with the drift $-\tilde b$, which is again divergence-free.
Since its solutions $\varphi$ vanish on~$\del\mathcal C$, the drift does not contribute to the $\rL^1$- and $\rL^2$-norms. 
In fact, $\norm\varphi_{\rL^1}$ is nonincreasing, and~$\norm\varphi_{\rL^2}^2$ satisfies the energy identity $\frac{\rd}{\rd t}\norm\varphi_{\rL^2}^2=-2\nu\norm{\nabla\varphi}_{\rL^2}^2$ of the heat equation.
Nash's inequality,  which follows from H\"older's and Sobolev's inequalities, yields that $\norm\varphi_{\rL^2}\le C\norm\varphi_{\rL^1}^{2/5}\norm{\nabla\varphi}_{\rL^2}^{3/5}$.
Applied to the extension of $\varphi$ by zero to $\R^3$, and combined with the energy identity and the monotonicity of $\norm\varphi_{\rL^1}$, it shows that the adjoint evolution maps $\rL^1$ to $\rL^2$ with norm at most $C(\nu(t-s))^{-3/4}$.
Here, $C$ is an absolute constant, which neither depends on $\mathcal C$ nor on $\tilde b$.
By duality, we conclude that $\norm{\mathcal T(t,s)}_{\rL^2\to\rL^\infty}\le C(\nu(t-s))^{-3/4}$.
Since $\norm{v^r_-(s)}_{\rL^2}\le\norm{b(s)}_{\rL^2}\le Ce^{A_s/8}\le Ce^{A_t/8}$ for $s\le t$ by~\eqref{eq:W-b}, as $A$ is nondecreasing, and $\int_0^t(t-s)^{-3/4}\rd s=4t^{1/4}$, we get
\[
 |\bar\Gamma(t)|\le\kappa_0r+C\kappa_0\nu^{-3/4}t^{1/4}e^{A_t/8}\quad \text{for }t\le T' .
\]
For $r\le1$ this is a bound for $|r\bar v^\theta|$, and for $r\ge1$ we divide by $r$, which gives the second bound in~\eqref{eq:W-radius}, thanks to $t^{1/4}\le T^{1/4}$.
\end{proof}

We now prove \autoref{thm:weak}(b).
By \autoref{lem:radius}, the coefficients on the right-hand sides of~\eqref{eq:W-energy} decay as the damping $A$ grows, which leads to a Gronwall inequality for $\norm J_{\rL^2}^2+\norm\Omega_{\rL^2}^2$ with the rate~$1+e^{-A/10}s^{8/5}$.
By~\eqref{eq:domination-swirl}, $s^{8/5}$ is bounded by $A'=\gamma^2$ up to a factor $\log(e+s)$, so the rate would be integrable in time without this factor.
We control the logarithm by an additional quartic estimate for the swirl, as in the proof of \autoref{lem:pair}.

\begin{proof}[Proof of \autoref{thm:weak}(b)]
Let $\gamma=g(s)$ with $s(t)=\norm{v^\theta(t)/r}_{\rL^4}$, where $g$ satisfies~\eqref{eq:domination-swirl}, and let~$T<\infty$.
We fix a path on which the bounds~\eqref{eq:W-radius} of \autoref{lem:radius} hold, which is the case a.s., and in the following, constants may depend on the path and on $T$.
We use $\tilde v^\theta$, $\mu$, and~$J=-\del_z(\tilde v^\theta/r)$ as defined before~\eqref{eq:W-U} and~\eqref{eq:W-J}, now with $\alpha=\frac38$, so that $\mu^{1/2}=e^{M-A/8}$.
The equations~\eqref{eq:W-U},~\eqref{eq:W-J}, and~\eqref{eq:W-Om}, as well as the inequalities~\eqref{eq:W-energy}, were derived for an arbitrary~$\alpha\in(0,\frac12)$ and do not depend on the form of the amplitude.

We first bound the coefficients on the right-hand sides.
Invoking the identity $\tilde v^\theta=e^{-3A/8}\bar v^\theta$ and the bound $|M|\le C+\frac1{16}A$, we deduce from the bounds~\eqref{eq:W-radius} that
\[
    \norm{\min\{r,1\}\,\tilde v^\theta}_{\rL^\infty}\le Ce^{-A/4},\quad\mu^{1/2}\le Ce^{-A/16},\quad \text{and} \quad \mu^{-1/2}e^{-A/4}\le Ce^{-A/16} .
\]
In particular, we have $\mathcal E^2=\mu e^{-3A/4}\le\mu\le C$.
For $r\le1$ we write $|\tilde v^\theta|^2=|r\tilde v^\theta|\,|\tilde v^\theta|/r$ and use~$v^\theta=\mu^{1/2}\tilde v^\theta$ to get $|\tilde v^\theta|^2\le Ce^{-A/4}\mu^{-1/2}|v^\theta/r|$, and for $r\ge1$ we have $|\tilde v^\theta|\le C$.
Consequently,
\begin{equation}\label{eq:W-coeff}
    |\tilde v^\theta|^2\le C\Bigl(1+e^{-A/16}\Bigl|\frac{v^\theta}r\Bigr|\Bigr)\quad\text{and}\quad\mu\frac{|\tilde v^\theta|}r=\mu^{1/2}\Bigl|\frac{v^\theta}r\Bigr|\le Ce^{-A/16}\Bigl|\frac{v^\theta}r\Bigr| .
\end{equation}

Next, we estimate the two vorticity quantities.
By H\"older's and Sobolev's inequalities, we have~$\norm f_{\rL^{8/3}}^2\le\norm f_{\rL^2}^{5/4}\norm f_{\rL^6}^{3/4}\le C\norm f_{\rL^2}^{5/4}\norm{\nabla f}_{\rL^2}^{3/4}$.
We apply this to $J$, to $\Omega$, and to $\nabla(v^r/r)$, for which \autoref{lem:elliptic} gives $\norm{\nabla(v^r/r)}_{\rL^{8/3}}^2\le C\norm\Omega_{\rL^2}^{5/4}\norm{\nabla\Omega}_{\rL^2}^{3/4}$.
Together with~\eqref{eq:W-coeff} and H\"older's inequality with the exponents $4$, $\frac83$, and $\frac83$, we obtain
\begin{align*}
    \int|\tilde v^\theta|\Bigl|\nabla\frac{v^r}r\Bigr||\nabla J|\rd x&\le\frac\nu4\norm{\nabla J}_{\rL^2}^2+\frac1\nu\int|\tilde v^\theta|^2\Bigl|\nabla\frac{v^r}r\Bigr|^2\rd x\\
    &\le\frac\nu4\norm{\nabla J}_{\rL^2}^2+C\int\Bigl|\nabla\frac{v^r}r\Bigr|^2\rd x+Ce^{-A/16}\int\Bigl|\frac{v^\theta}r\Bigr|\Bigl|\nabla\frac{v^r}r\Bigr|^2\rd x\\
    &\le\frac\nu4\norm{\nabla J}_{\rL^2}^2+C\norm\Omega_{\rL^2}^2+Ce^{-A/16}s\,\norm\Omega_{\rL^2}^{5/4}\norm{\nabla\Omega}_{\rL^2}^{3/4},\\
    2\int\mu\frac{|\tilde v^\theta|}r|J||\Omega|\rd x&\le Ce^{-A/16}s\,\norm J_{\rL^{8/3}}\norm\Omega_{\rL^{8/3}}\\
    &\le Ce^{-A/16}s\,\bigl(\norm J_{\rL^2}\norm\Omega_{\rL^2}\bigr)^{5/8}\bigl(\norm{\nabla J}_{\rL^2}\norm{\nabla\Omega}_{\rL^2}\bigr)^{3/8} .
\end{align*}
We insert these bounds into both inequalities in~\eqref{eq:W-energy}, and we use Young's inequality with the exponents $\frac83$ and $\frac85$, which turns the factor $e^{-A/16}s$ into $e^{-A/10}s^{8/5}$.
This yields
\begin{equation}\label{eq:W-VD}
    \frac{\rd}{\rd t}\bigl(\norm J_{\rL^2}^2+\norm\Omega_{\rL^2}^2\bigr)+\nu\bigl(\norm{\nabla J}_{\rL^2}^2+\norm{\nabla\Omega}_{\rL^2}^2\bigr)\le C\bigl(1+e^{-A/10}s^{8/5}\bigr)\bigl(\norm J_{\rL^2}^2+\norm\Omega_{\rL^2}^2\bigr).
\end{equation}

If $s^{8/5}\le C(1+\gamma^2)$, then~\eqref{eq:W-VD} already bounds $\norm J_{\rL^2}^2+\norm\Omega_{\rL^2}^2$ by Gronwall's inequality, since~$\gamma^2=A'$ and $\int_0^te^{-A/10}\rd A=10(1-e^{-A_t/10})\le10$.
However, assuming~\eqref{eq:domination-swirl}, we only have~$s^{8/5}\le C(1+\gamma^2\log(e+s))$.
To control the additional logarithm, we set
\[
    F=e^{-A}\,\frac{\bar v^\theta}r=e^{-M-A/2}\,\frac{v^\theta}r ,\qquad\text{so that}\qquad\norm F_{\rL^4}=e^{-M-A/2}s .
\]
Since $F$ is $\tilde v^\theta/r$ with $\alpha$ replaced by $1$, the equation for $\tilde v^\theta/r$ derived before~\eqref{eq:W-J}, which does not use~$\alpha<\frac12$, gives $\del_tF+b\cdot\nabla F-\nu(\Delta+(2/r)\del_r)F=-2(v^r/r)F-\gamma^2F$.
We test this equation with $4F^3$.
By~\eqref{eq:A-ibp}, the viscous term gives $-3\nu\norm{\nabla F^2}_{\rL^2}^2$ and a nonpositive term on the axis, the transport term vanishes, and the damping term gives $-4\gamma^2\norm F_{\rL^4}^4\le0$.
The stretching term~$-8\int(v^r/r)F^4\rd x$ is estimated as in the proof of \autoref{lem:pair}, i.e., by H\"older's inequality, \autoref{lem:elliptic}, the interpolation~$\norm{F^2}_{\rL^{12/5}}\le\norm{F^2}_{\rL^2}^{3/4}\norm{F^2}_{\rL^6}^{1/4}$, the Sobolev inequality, and Young's inequality.
In summary, we obtain
\[
    \frac{\rd}{\rd t}\norm F_{\rL^4}^4+3\nu\norm{\nabla F^2}_{\rL^2}^2\le8\Bigl\|\frac{v^r}r\Bigr\|_{\rL^6}\norm{F^2}_{\rL^{12/5}}^2\le3\nu\norm{\nabla F^2}_{\rL^2}^2+C\norm\Omega_{\rL^2}^{4/3}\norm F_{\rL^4}^4 .
\]
Since $\frac{\rd}{\rd t}(\norm F_{\rL^4}^4+\varepsilon)^{3/5}=\frac35(\norm F_{\rL^4}^4+\varepsilon)^{-2/5}\frac{\rd}{\rd t}\norm F_{\rL^4}^4\le C\norm\Omega_{\rL^2}^{4/3}(\norm F_{\rL^4}^4+\varepsilon)^{3/5}$ for $\varepsilon>0$, integrating in time, letting $\varepsilon\downarrow0$ by dominated convergence, and using Young's inequality for the second inequality, we find that, in integral form,
\[
    \frac{\rd}{\rd t}\norm F_{\rL^4}^{12/5}\le C\norm\Omega_{\rL^2}^{4/3}\norm F_{\rL^4}^{12/5}\le C\bigl(\norm\Omega_{\rL^2}^2+\norm F_{\rL^4}^{12/5}\bigr)\norm F_{\rL^4}^{8/5} .
\]
Moreover, $\norm F_{\rL^4}^{8/5}=e^{-8M/5-4A/5}s^{8/5}\le Ce^{-7A/10}s^{8/5}$ by~\eqref{eq:W-radius}.
Together with~\eqref{eq:W-VD}, this shows that, in integral form,
\begin{equation}\label{eq:W-Y}
    \frac{\rd}{\rd t}\log\bigl(1+\norm J_{\rL^2}^2+\norm\Omega_{\rL^2}^2+\norm F_{\rL^4}^{12/5}\bigr)\le C\bigl(1+e^{-A/10}s^{8/5}\bigr) .
\end{equation}
Furthermore, combining $s=e^{M+A/2}\norm F_{\rL^4}$ and $|M|\le C+\frac1{16}A$ by~\eqref{eq:W-radius}, we deduce that
\[
    \log(e+s)\le C\bigl(1+A+\log\bigl(1+\norm F_{\rL^4}^{12/5}\bigr)\bigr) .
\]

Finally, the assumption~\eqref{eq:domination-swirl} and $\gamma^2=A'$ yield $s^{8/5}\le C(1+A'\log(e+s))$.
Inserting this and the previous bound for $\log(e+s)$ into~\eqref{eq:W-Y}, we find that the logarithm on the left-hand side of~\eqref{eq:W-Y} grows at most at the rate $C(1+e^{-A/10}(1+A)A')$ times one plus itself.
Gronwall's inequality and~$\int_0^te^{-A/10}(1+A)\rd A\le\int_0^\infty e^{-x/10}(1+x)\rd x<\infty$ then show that this logarithm is bounded on $[0,T\wedge\tau_*)$.
Here, the initial value is finite, since $\norm{\Omega_0}_{\rL^2}\le\norm{\Delta b_0}_{\rL^2}$ by~\eqref{eq:sensor}, and since~$\norm{J(0)}_{\rL^2}\le\frac12\norm{\Delta w_0}_{\rL^2}$ and $\norm{F(0)}_{\rL^4}=\norm{v_0^\theta/r}_{\rL^4}\le C\norm{w_0}_{\rH^2}$ by \autoref{lem:axi} and Sobolev's inequality.
Thus, $\norm\Omega_{\rL^2}$ is bounded on $[0,T\wedge\tau_*)$.
By~\eqref{eq:H}, $\norm{\bar V^2}_{\rL^2}^2$ is bounded as well, and so is~$\norm{V^2}_{\rL^2}^2=\mathcal E^4\norm{\bar V^2}_{\rL^2}^2$, since~$\mathcal E^2\le C$.
Therefore, \autoref{lem:continuation} gives $\bP(\tau_*\le T)=0$, and taking the union over $T\in\N$ proves the claim.
\end{proof}

\appendix
\section{Axisymmetric calculus}\label{app:calculus}
We collect the formulas in cylindrical coordinates which are used in the paper, and we prove some elementary properties of axisymmetric fields. 
The frame satisfies $\del_\theta\bfe_r=\bfe_\theta$ and $\del_\theta\bfe_\theta=-\bfe_r$, and all other derivatives of $\bfe_r$, $\bfe_\theta$, $\bfe_z$ vanish. 
Hence, for an axisymmetric scalar function $\Phi=\Phi(r,z)$, with~$\Delta\Phi=\del_r^2\Phi+r^{-1}\del_r\Phi+\del_z^2\Phi$, it holds that
\begin{equation}\label{eq:A-laplace}
    \Delta(\Phi\bfe_r)=\Bigl(\Delta-\frac1{r^2}\Bigr)\Phi\,\bfe_r,\qquad\Delta(\Phi\bfe_\theta)=\Bigl(\Delta-\frac1{r^2}\Bigr)\Phi\,\bfe_\theta,\qquad\Delta(\Phi\bfe_z)=\Delta\Phi\,\bfe_z,
\end{equation}
and
\begin{equation}\label{eq:A-L}
    \Bigl(\Delta-\frac1{r^2}\Bigr)(r\Phi)=r\Bigl(\Delta+\frac2r\del_r\Bigr)\Phi .
\end{equation}
For an axisymmetric field $v=v^r\bfe_r+v^\theta\bfe_\theta+v^z\bfe_z=b+w$ we have $\mdiv v=\del_r v^r+r^{-1}v^r+\del_zv^z$ and
\begin{equation}\label{eq:A-gradient}
    |\nabla v|^2=|\nabla v^r|^2+|\nabla v^\theta|^2+|\nabla v^z|^2+\frac{(v^r)^2+(v^\theta)^2}{r^2}.
\end{equation}
Moreover, with $b\cdot\nabla=v^r\del_r+v^z\del_z$, we get
\begin{equation}\label{eq:A-convection}
    \begin{aligned}
        (b\cdot\nabla)b
        &=(b\cdot\nabla)v^r\,\bfe_r+(b\cdot\nabla)v^z\,\bfe_z,\qquad(w\cdot\nabla)w=-\frac{(v^\theta)^2}r\bfe_r,\\
        (b\cdot\nabla)w+(w\cdot\nabla)b
        &=\Bigl((b\cdot\nabla)v^\theta+\frac{v^r v^\theta}r\Bigr)\bfe_\theta .
    \end{aligned}
\end{equation}
Finally, since $\rd x=r\rd r\rd\theta\rd z$, for axisymmetric $\Phi$ which decays at infinity, we have
\begin{equation}\label{eq:A-ibp}
    \int\frac{\del_r\Phi}r\rd x=-2\pi\int_\R\Phi(0,z)\rd z,\qquad\int r\,\del_r\Phi\rd x=-2\int\Phi\rd x .
\end{equation}

The following lemma collects the properties of the projections $\cR$ and $\cS$ and some elementary estimates for the swirl part $w$.

\begin{lem}\label{lem:axi}
Let $s\ge0$. 
Then, $\cR$ and $\cS=\Id-\cR$ are orthogonal projections on $\Hax s$, with respect to the inner products of $\rL^2$, $\dot\rH^1$, and $\dot\rH^2$, and they commute with $\Delta$.
Moreover, the following hold.
\begin{enumerate}[(i)]
    \item For $v\in\Hax1$ we have $|\nabla w|^2=|\nabla v^\theta|^2+|v^\theta/r|^2$ a.e., where $\nabla v^\theta$ is the gradient of the scalar function $v^\theta(r,z)$. 
    In particular, we get $|\nabla v^\theta|\le|\nabla w|$ and $\norm{v^\theta/r}_{\rL^2}\le\norm{\nabla w}_{\rL^2}$.
    \item For $v\in\Hax2$ and $f=v^\theta/r$ it holds that $\norm{\Delta w}_{\rL^2}^2=\norm{r\Delta f}_{\rL^2}^2+4\norm{\nabla f}_{\rL^2}^2$, and it especially follows that $\norm{\nabla f}_{\rL^2}\le\frac12\norm{\Delta w}_{\rL^2}$.
    \item For $v\in\Hax2$ we find that $\cR\cB(v)=\cB(b)+\cB(w)$ and $\cS\cB(v)=(b\cdot\nabla)w+\frac{v^r}r w$.
\end{enumerate}
\end{lem}
\begin{proof}
We use the formulas~\eqref{eq:A-laplace}--\eqref{eq:A-ibp}.
Since $\mdiv(v^\theta\bfe_\theta)=r^{-1}\del_\theta v^\theta=0$, both $b$ and $w$ are divergence-free.
By~\eqref{eq:A-laplace}, the Laplacian acts on each component separately, i.e.,
\[
    \Delta v=\Bigl(\Delta-\frac1{r^2}\Bigr)v^r\,\bfe_r+\Bigl(\Delta-\frac1{r^2}\Bigr)v^\theta\,\bfe_\theta+\Delta v^z\,\bfe_z ,
\]
so that $\Delta b$ is meridional and $\Delta w$ is a swirl field.
In other words, $\cR$ and $\cS$ commute with $\Delta$. 
The orthogonality in $\rL^2$ is pointwise, and it carries over to $\dot\rH^1$ and $\dot\rH^2$ thanks to the identities~$(\nabla b,\nabla w)_{\rL^2}=-(\Delta b,w)_{\rL^2}=0$ and $(\Delta b,\Delta w)_{\rL^2}=0$. 

Part~(i) is contained in~\eqref{eq:A-gradient}. 
For~(ii) we note that $w=f(x_h^\perp,0)$ gives $\Delta w=(\Delta f\,x_h^\perp+2\nabla_h^\perp f,0)$ with $\nabla_h^\perp f=(-\del_2f,\del_1f)$, so $|\Delta w|^2=r^2|\Delta f|^2+4|\nabla_hf|^2+4\Delta f\,(x_h\cdot\nabla_hf)$.
An integration by parts gives $\int\Delta f\,(x_h\cdot\nabla_hf)\rd x=\norm{\nabla f}_{\rL^2}^2-\norm{\nabla_hf}_{\rL^2}^2$, first for smooth compactly supported fields and then by density. 

For~(iii) we write $(v\cdot\nabla)v=\mathbf m+\mathbf s$ with $\mathbf m=(b\cdot\nabla)b+(w\cdot\nabla)w$ and $\mathbf s=(b\cdot\nabla)w+(w\cdot\nabla)b$.
By~\eqref{eq:A-convection}, $\mathbf m$ is a meridional field, and $\mathbf s=\bigl((b\cdot\nabla)v^\theta+r^{-1}v^r v^\theta\bigr)\bfe_\theta=(b\cdot\nabla)w+\frac{v^r}r w$ is a swirl field. 
As we have observed above, swirl fields are divergence-free, so $\PP\mathbf s=\mathbf s$.
On the other hand, we get~$\PP\mathbf m=\mathbf m-\nabla\pi$ with $\Delta\pi=\mdiv\mathbf m$.
The axisymmetry of $\mdiv\mathbf m$ implies that $\pi$ is also axisymmetric, and $\nabla\pi=\del_r\pi\,\bfe_r+\del_z\pi\,\bfe_z$ is meridional. 
This means that $\PP\mathbf m$ is also meridional, and $\cB(v)=\PP\mathbf m+\mathbf s$ is the decomposition of $\cB(v)$ into its meridional and its swirl part, i.e., $\cR\cB(v)=\PP\mathbf m=\cB(b)+\cB(w)$ and $\cS\cB(v)=\mathbf s$, as asserted.
\end{proof}

The next lemma collects the estimates for $\omega^\theta$, $\Omega$, and $v^r/r$ used throughout the paper.
The bounds for $v^r/r$ are well known, see~\cite{HLL:08,Lei:15,MZ:13} and in particular~\cite[Lemma~2.1]{LZ:17}.

\begin{lem}\label{lem:elliptic}
Let $v\in\Hax2$.
Then, the following hold.
\begin{enumerate}[(i)]
    \item We have
    \begin{equation}\label{eq:vort-norms}
        \norm{\omega^\theta}_{\rL^2}=\norm{\nabla b}_{\rL^2} \quad \text{and} \quad \norm{\nabla(\omega^\theta\bfe_\theta)}_{\rL^2}=\norm{\Delta b}_{\rL^2} .
    \end{equation}
    \item It holds that
    \begin{equation}\label{eq:sensor}
        \norm\Omega_{\rL^2}\le\norm{\Delta b}_{\rL^2}\quad \text{and, if } v\in\Hax3, \quad \norm{\nabla\Omega}_{\rL^2}\le\tfrac12\norm{\Delta(\omega^\theta\bfe_\theta)}_{\rL^2}\le C\norm v_{\rH^3}.
    \end{equation}
    In particular, $v\mapsto\Omega$ is a bounded linear map from $\Hax2$ to $\rL^2$.
    \item We have $\norm{\nabla(v^r/r)}_{\rL^2}\le\norm\Omega_{\rL^2}$, and hence $\norm{v^r/r}_{\rL^6}\le C\norm\Omega_{\rL^2}$.
    If $v\in\Hax3$, then moreover $\norm{\nabla^2(v^r/r)}_{\rL^2}\le C\norm{\del_z\Omega}_{\rL^2}$ and
    \begin{equation}\label{eq:ZrD}
        \norm\Omega_{\rL^2}^2\le \norm{\nabla b}_{\rL^2}\norm{\nabla\Omega}_{\rL^2} .
    \end{equation}
\end{enumerate}
\end{lem}
\begin{proof}
Both $b$ and the swirl field $\omega^\theta\bfe_\theta$ are divergence-free, and $\nabla\times(\omega^\theta\bfe_\theta)=\nabla\times\nabla\times b=-\Delta b$.
Since $\norm{\nabla f}_{\rL^2}^2=\norm{\nabla\times f}_{\rL^2}^2+\norm{\mdiv f}_{\rL^2}^2$ for all $f\in\rH^1(\R^3;\R^3)$ by Plancherel's theorem, this yields~(i).

For~(ii) we note that $\omega^\theta\bfe_\theta=\nabla\times b$ belongs to $\Hax1$, and to $\Hax2$ if $v\in\Hax3$, since~$\cR$ is bounded on $\Hax s$.
Applying \autoref{lem:axi}(i), respectively~(ii), to this field yields~\eqref{eq:sensor}.

For~(iii) the bounds for $v^r/r$ are shown in~\cite[Lemma~2.1]{LZ:17} for smooth, compactly supported~$v$, and the general case follows by density, using~\eqref{eq:sensor}.
The bound in $\rL^6$ is then a consequence of the Sobolev inequality.
Finally, since $r\,\Omega=\omega^\theta$, the last identity in~\eqref{eq:A-ibp} with $\Phi=\Omega^2$ gives~$\norm\Omega_{\rL^2}^2=-\int\Omega\,r\,\del_r\Omega\rd x\le\norm{\omega^\theta}_{\rL^2}\norm{\del_r\Omega}_{\rL^2}$, and~\eqref{eq:ZrD} follows from~(i), as asserted.
\end{proof}

\subsection*{Acknowledgments}
I.K.\ was supported in part by the Simons grant SFI-MPS-TSM-00025796.

Parts of this work were carried out with the assistance of Claude Fable~5.2.
It was used to draft and edit parts of the manuscript, to propose and check arguments, and for typesetting.
The main ideas and the overall approach are due to the authors, who have checked all arguments and take full responsibility for the content of this paper.


\begin{thebibliography}{99}

\bibitem{Agr:26}
A.~Agresti,
\emph{On the absence of blow-up in the 3D Navier--Stokes equations with transport noise},
preprint, arXiv:2607.15140 (2026).
\href{https://doi.org/10.48550/arXiv.2607.15140}{doi:10.48550/arXiv.2607.15140}.

\bibitem{AV:24}
A.~Agresti and M.~Veraar,
\emph{The critical variational setting for stochastic evolution equations},
Probab. Theory Related Fields \textbf{188} (2024), no.~3--4, 957--1015.
\href{https://doi.org/10.1007/s00440-023-01249-x}{doi:10.1007/s00440-023-01249-x}.

\bibitem{AV:25}
A.~Agresti and M.~Veraar,
\emph{Nonlinear SPDEs and maximal regularity: an extended survey},
NoDEA Nonlinear Differential Equations Appl. \textbf{32} (2025), no.~6, Art.~123.
\href{https://doi.org/10.1007/s00030-025-01090-2}{doi:10.1007/s00030-025-01090-2}.

\bibitem{BMX:25}
M.~Bagnara, M.~Maurelli, and F.~Xu,
\emph{No blow-up by nonlinear It\^o noise for the Euler equations},
Electron. J. Probab. \textbf{30} (2025), Art.~81, 1--29.
\href{https://doi.org/10.1214/25-EJP1316}{doi:10.1214/25-EJP1316}.

\bibitem{BK:26}
F.~Brandt and I.~Kukavica,
\emph{Regularizing the Navier--Stokes equations by one noise component},
preprint, arXiv:2611.02557 (2026).
\href{https://doi.org/10.48550/arXiv.2611.02557}{doi:10.48550/arXiv.2611.02557}.

\bibitem{CFZ:17}
H.~Chen, D.~Fang, and T.~Zhang,
\emph{Regularity of 3D axisymmetric Navier--Stokes equations},
Discrete Contin. Dyn. Syst. \textbf{37} (2017), no.~4, 1923--1939.
\href{https://doi.org/10.3934/dcds.2017081}{doi:10.3934/dcds.2017081}.

\bibitem{DZ:19}
L.~Du and T.~Zhang,
\emph{Global existence of axisymmetric pathwise solutions for stochastic
three-dimensional axisymmetric Navier--Stokes equations},
East Asian J. Appl. Math. \textbf{9} (2019), no.~3, 447--464.
\href{https://www.global-sci.com/EAJAM/article/view/9434}{Publisher's page}.

\bibitem{FL:21}
F.~Flandoli and D.~Luo,
\emph{High mode transport noise improves vorticity blow-up control in 3D Navier--Stokes equations},
Probab. Theory Related Fields \textbf{180} (2021), no.~1--2, 309--363.
\href{https://doi.org/10.1007/s00440-021-01037-5}{doi:10.1007/s00440-021-01037-5}.

\bibitem{GHV:14}
N.~E.~Glatt-Holtz and V.~C.~Vicol,
\emph{Local and global existence of smooth solutions for the stochastic Euler equations with multiplicative noise},
Ann. Probab. \textbf{42} (2014), no.~1, 80--145.
\href{https://doi.org/10.1214/12-AOP773}{doi:10.1214/12-AOP773}.

\bibitem{HLL:24}
W.~Hong, S.~Li, and W.~Liu,
\emph{Stochastic PDEs with generalized coercivity: global well-posedness and finite time extinction},
preprint, arXiv:2407.06840v6 (2026).
\href{https://doi.org/10.48550/arXiv.2407.06840}{doi:10.48550/arXiv.2407.06840}.

\bibitem{HLL:08}
T.~Y.~Hou, Z.~Lei, and C.~Li,
\emph{Global regularity of the 3D axi-symmetric Navier--Stokes equations with anisotropic data},
Comm. Partial Differential Equations \textbf{33} (2008), no.~9, 1622--1637.
\href{https://doi.org/10.1080/03605300802108057}{doi:10.1080/03605300802108057}.

\bibitem{Kub:10}
A.~Kubica,
\emph{Remarks on interior regularity criterion for an axially symmetric suitable weak solution to the Navier--Stokes equations},
preprint, arXiv:1003.3213 (2010).
\href{https://doi.org/10.48550/arXiv.1003.3213}{doi:10.48550/arXiv.1003.3213}.

\bibitem{Lad:68}
O.~A.~Ladyzhenskaya,
\emph{On unique solvability \textquotedblleft in the large\textquotedblright{} of three-dimensional Cauchy problem for Navier--Stokes equations with axial symmetry},
Zap. Nau\v{c}n. Sem. Leningrad. Otdel. Mat. Inst. Steklov. (LOMI) \textbf{7} (1968), 155--177.
\href{https://www.mathnet.ru/eng/znsl2240}{Math-Net.Ru: znsl2240}.

\bibitem{Lei:15}
Z.~Lei,
\emph{On axially symmetric incompressible magnetohydrodynamics in three dimensions},
J. Differential Equations \textbf{259} (2015), no.~7, 3202--3215.
\href{https://doi.org/10.1016/j.jde.2015.04.017}{doi:10.1016/j.jde.2015.04.017}.

\bibitem{LZ:17}
Z.~Lei and Q.~S.~Zhang,
\emph{Criticality of the axially symmetric Navier--Stokes equations},
Pacific J. Math. \textbf{289} (2017), no.~1, 169--187.
\href{https://doi.org/10.2140/pjm.2017.289.169}{doi:10.2140/pjm.2017.289.169}.

\bibitem{MZ:13}
C.~Miao and X.~Zheng,
\emph{On the global well-posedness for the Boussinesq system with horizontal dissipation},
Comm. Math. Phys. \textbf{321} (2013), no.~1, 33--67.
\href{https://doi.org/10.1007/s00220-013-1721-2}{doi:10.1007/s00220-013-1721-2}.

\bibitem{NP:00}
J.~Neustupa and M.~Pokorn\'y,
\emph{An interior regularity criterion for an axially symmetric suitable
weak solution to the Navier--Stokes equations},
J. Math. Fluid Mech. \textbf{2} (2000), no.~4, 381--399.
\href{https://doi.org/10.1007/PL00000960}{doi:10.1007/PL00000960}.

\bibitem{NP:01}
J.~Neustupa and M.~Pokorn\'y,
\emph{Axisymmetric flow of Navier--Stokes fluid in the whole space with non-zero angular velocity component},
Math. Bohem. \textbf{126} (2001), no.~2, 469--481.
\href{https://doi.org/10.21136/MB.2001.134015}{doi:10.21136/MB.2001.134015}.

\bibitem{Pal:26}
S.~Palasek,
\emph{A logarithmic regularity criterion for the axisymmetric Navier--Stokes equations},
preprint, arXiv:2610.29012 (2026).
\href{https://doi.org/10.48550/arXiv.2610.29012}{doi:10.48550/arXiv.2610.29012}.

\bibitem{RZZ:14}
M.~R\"ockner, R.~Zhu, and X.~Zhu,
\emph{Local existence and non-explosion of solutions for stochastic fractional partial differential equations driven by multiplicative noise},
Stochastic Process. Appl. \textbf{124} (2014), no.~5, 1974--2002.
\href{https://doi.org/10.1016/j.spa.2014.01.010}{doi:10.1016/j.spa.2014.01.010}.

\bibitem{UY:68}
M.~R.~Ukhovskii and V.~I.~Yudovich,
\emph{Axially symmetric flows of ideal and viscous fluids filling the whole space},
J. Appl. Math. Mech. \textbf{32} (1968), no.~1, 52--62.
\href{https://doi.org/10.1016/0021-8928(68)90147-0}{doi:10.1016/0021-8928(68)90147-0}.

\bibitem{Wei:16}
D.~Wei,
\emph{Regularity criterion to the axially symmetric Navier--Stokes equations},
J. Math. Anal. Appl. \textbf{435} (2016), no.~1, 402--413.
\href{https://doi.org/10.1016/j.jmaa.2015.09.088}{doi:10.1016/j.jmaa.2015.09.088}.

\bibitem{QSZ:15}
Q.~S.~Zhang,
\emph{A critical regularity condition on the angular velocity of axially symmetric Navier--Stokes equations},
preprint, arXiv:1505.00528 (2015).
\href{https://doi.org/10.48550/arXiv.1505.00528}{doi:10.48550/arXiv.1505.00528}.

\bibitem{QSZ:26}
Q.~S.~Zhang,
\emph{On partial type~I solutions to the axially symmetric
Navier--Stokes equations}, preprint, arXiv:2604.07785 (2026).
\href{https://doi.org/10.48550/arXiv.2604.07785}{doi:10.48550/arXiv.2604.07785}.

\bibitem{ZZ:16}
Z.~Zhang,
\emph{Remarks on regularity criteria for the Navier--Stokes equations with axisymmetric data},
Ann. Polon. Math. \textbf{117} (2016), no.~2, 181--196.
\href{https://doi.org/10.4064/ap3856-3-2016}{doi:10.4064/ap3856-3-2016}.

\end{thebibliography}
\end{document}